\documentclass[12pt]{amsart}

\usepackage{amsmath, amssymb, mathtools, mathrsfs}
\usepackage{float}
\usepackage{fullpage}

\renewcommand{\a}{\alpha}
\newcommand{\C}{\mathbb C}
\newcommand{\bD}{\mathbb D}
\newcommand{\Z}{\mathbb Z}
\newcommand{\cH}{\mathcal{H}}
\newcommand{\cA}{\mathcal{A}}
\newcommand{\cD}{\mathcal{D}}
\newcommand{\cT}{\mathcal{T}}
\newcommand{\mZ}{\mathcal Z}
\newcommand{\bH}{\mathbb{H}}
\newcommand{\bS}{\mathbb{S}}
\newcommand{\tY}{\widetilde{Y}}
\newcommand{\fS}{\mathfrak{S}}
\newcommand{\fgl}{\mathfrak{gl}}
\newcommand{\sD}{\mathscr{D}}
\DeclareMathOperator{\Res}{Res}

\DeclareMathOperator{\id}{id}
\DeclareMathOperator{\gr}{gr}

\DeclareMathOperator{\trig}{trig}
\DeclareMathOperator{\rat}{rat}
\newcommand{\mvd}{\mathrm{vD}}

\renewcommand{\qedsymbol}{$\blacksquare$}

\numberwithin{equation}{section}
\newtheorem{theorem}{Theorem}[section]
\newtheorem{lemma}[theorem]{Lemma}
\newtheorem{prop}[theorem]{Proposition}
\newtheorem{corollary}[theorem]{Corollary}

\theoremstyle{definition}

\newtheorem{remark}[theorem]{Remark}
\newtheorem{example}[theorem]{Example}

\usepackage{tikz}
\usepackage{tikz-cd}
\usetikzlibrary{arrows, arrows.meta}
\usepackage{color}
\usepackage{hyperref}
\usepackage{longtable}
\usepackage[british]{babel}

\usepackage{graphicx}
\graphicspath{ {./images/} }
\allowdisplaybreaks

\title[New endomorphisms in the theory of DAHA]{New endomorphisms in the theory of DAHA and Van Diejen type systems in external fields}
\author{Martin Vrabec}
\address{Max Planck Institute for Mathematics, Vivatsgasse 7, Bonn 53111, Germany}
\email{vrabec@mpim-bonn.mpg.de}

\begin{document}
\setlength{\jot}{1.5ex}

\maketitle
\vspace{-1em}
\begin{center}
    With an appendix by Leonid Rybnikov
\end{center}

\begin{abstract}
    By using certain new algebra endomorphisms, defined on suitable subalgebras of the double affine Hecke algebra (DAHA) of type $GL_n$, that generalise a well-known braid group action, we construct commutative subalgebras of the DAHA whose action on symmetric poly\-nomials produces integrable $q$-difference operators, new and old, related to the Macdonald--Ruijsenaars model. 
    In particular, we obtain an analogue of Cherednik operators for the Macdonald--Ruijsenaars system with an external Morse potential introduced by Van Diejen and some generalisations thereof. Along the way, we obtain certain flat deformations of the polynomial affine Hecke algebra inside DAHA.
    Through a differential limit, we obtain an analogue of trigonometric Dunkl operators for the Calogero--Moser system with Morse terms.
\end{abstract}

\tableofcontents

\section{Introduction}

Ruijsenaars proposed in~\cite{R'87} a quantum integrable relativistic generalisation of the trigonometric Calogero--Moser (CM) model of type~$A_{n-1}$. 
His system can be given by the multiplicative difference operator
\begin{equation}\label{eqn: MR}
    \sum_{i=1}^n \bigg( \prod_{j \neq i}^n \frac{\tau^2 X_i - X_j}{X_i - X_j} \bigg)t_i,
\end{equation}
where $t_i$ is the $q$-shift operator acting on functions $f$ by 
\begin{equation*}
    (t_i f)(X_1, \dots, X_n) = f(X_1, \dots, q X_i, \dots, X_n),
\end{equation*}
$q$ is a relativistic parameter (the non-relativistic degeneration corresponds to a $q \to 1$ limit), $\tau \in \C^\times$ is a coupling constant, and $X_i$ are exponentiated coordinates of the particles. 

The CM model is a famous example of a many-body integrable system, and its study goes back to the works of Calogero~\cite{C'71}, Sutherland~\cite{S'72}, and Moser~\cite{M'75}.
Their original systems have been extensively generalised over the years in various ways, for instance, they admit generalisations associated with special collections of vectors, such as root systems of Lie algebras.
Versions of the operator~\eqref{eqn: MR} for other root systems were first introduced by Macdonald. They are diagonalised by the celebrated Macdonald polynomials~\cite{M}, which generalise several classical families of special functions. 

The Macdonald--Ruijsenaars (MR) system is intimately related to Cherednik's double affine Hecke algebras (DAHA, or Cherednik algebras)~\cite{Cherednik}, while the trigonometric CM system is related to their degeneration called trigonometric Cherednik algebras. These algebras are very active and diverse research areas with deep connections to geometry and a rich representation theory. The operator~\eqref{eqn: MR} and its quantum integrals can be realised via an action on $\C[X_1^{\pm 1}, \dots, X_n^{\pm 1}]$ of symmetric combinations of the commuting Cherednik elements $Y_i$ of the DAHA $\bH_n = \bH_{n, q, \tau}$  of type $GL_n$, which acts faithfully on $\C[X_1^{\pm 1}, \dots, X_n^{\pm 1}]$ and is generated by $Y_i^{\pm 1}$, $X_i^{\pm 1}$ (acting by multiplication), $1 \leq i \leq n$, and the generators $T_k$, $1 \leq k \leq n-1$, of the finite Hecke algebra of type $A_{n-1}$ acting via Demazure--Lusztig operators \cite{Cherednik}. DAHAs of other types give versions of \eqref{eqn: MR} for other root systems.
Similarly, the trigonometric CM system can be obtained via the polynomial representation of the trigonometric Cherednik algebra, using trigonometric Dunkl operators~\cite{Ch'91, HeckmanTrig}.

In this paper, we develop a construction in the DAHA $\bH_n$ that yields an analogue of Cherednik elements for a difference integrable system introduced by Van Diejen, called the MR system with Morse potential. They play an analogous role for this system as the usual Cherednik elements play for the MR model.   
Moreover, our construction leads to new generalisations of Van Diejen's system as well as to other new integrable difference operators. 

Van Diejen's model in question describes $n$ relativistic particles interacting pairwise through an MR-type interaction in an additional external field of an exponential type.
The quantum Hamiltonian of this system is given by the following operator first introduced in \cite{vD} (written here in the gauge from~\cite[(2.1)]{vDE})

\begin{equation}\label{eqn: VD-E op}
    \begin{aligned}
    H &= \sum_{i=1}^n \Bigg( (1-\tau_0 X_i^{-1}) (1-\tau_3 X_i^{-1}) 
    \left(\prod_{j \neq i}^n \frac{\tau^2 X_i - X_j}{X_i - X_j} \right) t_i  \\
    &\qquad + \left. \frac{q \tau_0 \tau_3}{\tau_1 \tau_2} (1-\tau_1 X_i^{-1}) (1-\tau_2 X_i^{-1})  
    \left(\prod_{j \neq i}^n \frac{\tau^{-2} X_i - X_j}{X_i - X_j} \right) t_i^{-1} \right. \\
    &\qquad +  \Big( \frac{q \tau_0 \tau_3}{\tau_1 \tau_2}(\tau_1 + \tau_2) + \tau_0 + \tau_3 \Big) X_i^{-1} - \tau_0\tau_3(1+q)X_i^{-2} 
    \Bigg) \\
    &\qquad - \tau_0 \tau_3(\tau^2-q)(\tau^{-2}-1) \sum_{i < j}^n X_i^{-1} X_j^{-1},
\end{aligned}
\end{equation}
where
$\tau_r \in \C^\times$ ($r=0,\dots, 3$) are coupling constants for the external potential.
The external field can be turned off by putting $\tau_r = \varepsilon$ for $r=0,\dots, 3$ and letting $\varepsilon \to 0$, in which case the Hamiltonian $H$~\eqref{eqn: VD-E op} reduces to a sum of two standard Macdonald operators.

Van Diejen obtained the Hamiltonian $H$ in~\cite{vD} from Koornwinder's operator (an operator of Macdonald type for the root system $(C_n^\vee, C_n)$)~\cite{Koornwinder_1992} by a limit in which the centre of mass of the system is sent to infinity in such a way that only the type~$A$ permutation symmetry of the operator survives and the Morse terms appear.
Van Diejen proved that $H$ is integrable by computing the corresponding limit of his explicit formulas from~\cite{vD2} for a complete set of quantum integrals for Koornwinder's operator.

If one takes the $q \to 1$ limit in a suitable way (one firstly needs to reparameterise the coupling constants and renormalise the Hamiltonian) \cite{vD}, then $H$ reduces to the trigonometric CM Hamiltonian (in radial gauge) with Morse potential terms introduced, at the classical level, by Inozemtsev~\cite{Inozemtsev} (who also considered some more general external potentials) of the form
\begin{equation*}
       \sum_{i=1}^n\left(\partial_{x_i}^2+\alpha e^{-x_i} + \beta e^{-2x_i} \right)  - \sum_{i<j}^n c \coth\left(\frac{x_i - x_j}{2}\right)(\partial_{x_i} - \partial_{x_j})  \quad (\alpha, \beta, c \in \C, \, X_i = e^{x_i}).
\end{equation*}
The case $\beta=0$ had appeared earlier in the work of Adler \cite{Adler}. The rational degeneration of the CM system with Morse potential is the rational CM system in harmonic confinement. 

In the quantum case, the CM system with Morse terms has eigenfunctions related to multivariable Bessel polynomials~\cite{HallnasBessel}. 
Van Diejen studied the spectrum and eigenfunctions of the Hamiltonian~\eqref{eqn: VD-E op} in~\cite{vD3}.
Later, Van Diejen together with Emsiz studied in~\cite{vDE} the spectral problem for a version of the operator $H$ acting on functions supported on a lattice. They proved that the lattice version of~$H$ is diagonalised by multivariable continuous dual $q$-Hahn polynomials (which can be obtained as a limit of Koornwinder's polynomials), with the operator acting on the parameters indexing this family of polynomials, in analogy with Pieri-type formulas for Macdonald operators.   

We now explain the origins behind the construction that we develop in this paper.

In~\cite{Feigin_2023}, we discovered a new family of algebra endomorphisms $\{\theta_f\}_{f \in \C[z^{\pm1}]}$ defined on the subalgebra $\langle  T_k, Y_i^{\pm 1}, X_i^{-1} \mid 1 \leq i \leq n, \, 1 \leq k \leq n-1\rangle$ of the DAHA~$\bH_n$, where each $\theta_f$ can be interpreted as a generalisation of the action (restricted to this subalgebra) of one of the generators, denoted here by $\rho$, of the braid group on three strands $B_3 = \langle \rho, \rho' \mid \rho\rho'\rho = \rho'\rho \rho' \rangle$, which has a well-known action on $\bH_n$ by algebra automorphisms. The map $\theta_f$ acts by
 \begin{equation*}
        T_k \mapsto T_k, \quad Y_i^{\pm 1} \mapsto Y_i^{\pm 1}, \quad X_i^{-1} \mapsto T_i \cdots T_{n-1} X_n^{-1} f(Y_n) T_{n-1} \cdots T_i.
    \end{equation*}

The $B_3$-action is important, in particular, in producing many non-trivial commutative subalgebras of~$\bH_n$ (and hence difference integrable systems) starting from the subalgebra generated by the commuting Cherednik elements~$Y_i$.
On the spherical DAHA, it descends to an $SL_2(\Z)$-action. Direct analogues of the maps $\rho$ and $\rho'$ in the closely related context of quantum toroidal algebras have been extensively used in that theory and produce many commutative subalgebras there as well. See, for example, the paper~\cite{MMP1} by Mironov, Morozov, and Popolitov, where they studied the corresponding `commutative ray' subalgebras in the Ding--Iohara--Miki algebra (also known as quantum toroidal~$\fgl_1$), labelled by pairs of coprime integers $(a,b)$, and studied the resulting integrable difference operators. See also their later papers \cite{MMP2, MMP3}, where they investigated eigenfunctions for the integrable systems corresponding to the subset of so-called `integer rays' labelled by $(-1,b)$ with $b \in \Z_{>0}$ using earlier work of Chalykh~\cite{CE}; and their recent papers~\cite{MMP4, MMP7, MMP6, MMP5}, where they also investigate (eigenfunctions of) what they call twisted Cherednik operators of the DAHA corresponding to the integer-ray systems.

In~\cite{Feigin_2023}, we used the endomorphisms $\theta_f$ to construct new integrable difference operators generalising a particular degenerate case of the Hamiltonian~\eqref{eqn: VD-E op} and extending the systems from the paper~\cite{BEF} by Braverman, Etingof, and Finkelberg (cf.~also~\cite{CE, ChalykhFairon}). We also used a particular $\theta_f$ in the construction of a special subalgebra of the DAHA that flatly deforms a crossed product of the symmetric group $\fS_n$ with a quotient of the quantum group $U_q(\fgl_n)$.

As we show in this paper, the maps $\theta_f$ can, in some circumstances, be combined with an analogous generalisation $\theta'_f$ of the action of the second generator $\rho'$ of $B_3$ (related via Cherednik's anti-involution of the DAHA) to produce more general commutative subalgebras of~$\bH_n$ and interesting integrable MR-type difference operators with external terms, including the full Hamiltonian~\eqref{eqn: VD-E op} as well as many other new unexplored systems. They can be regarded as a simultaneous generalisation of the systems considered in~\cite{Feigin_2023}, systems studied by Di Francesco and Kedem in~\cite{DFK}, and systems from~\cite{MMP1}.
It would be interesting to see if our construction can have a counterpart also on the quantum toroidal side.

The structure of the paper is as follows. In Section~\ref{sec: DAHA}, we recall the definition of the DAHA of type $GL_n$. In Section~\ref{sec: endos}, we describe the families of endomorphisms $\{\theta_f\}$, $\{\theta'_f\}$. 
In Section~\ref{sec: commutative subalgs}, we first recall how commutative subalgebras of $\bH_n$ whose action in the polynomial representation preserves the subspace of symmetric polynomials produce commutative algebras of difference operators. 
In Section~\ref{sec: gen vD}, we then use $\{\theta_f\}$, $\{\theta'_f\}$ to obtain an analogue of Cherednik operators for Van Diejen's system~\eqref{eqn: VD-E op} and produce new generalisations thereof. In Section~\ref{sec: other external potentials}, we consider systems with other types of external potentials, and in particular, a special case of another Van Diejen's operator (from~\cite[Section III.~D]{vD}), as well as systems with new types of external terms. In Section~\ref{sec: differential case}, we derive an analogue of trigonometric Dunkl operators for the CM system with Morse potential through a differential limit.

\section{DAHA of type $GL_n$}\label{sec: DAHA}
Let $n \geq 2$.
We recall here the definition of the DAHA of type $GL_n$ from~\cite[Chapter 1]{Cherednik}. 
Let $\tau \in \C^\times$, and let $q \in \C^\times$ be not a root of unity. The DAHA~$\bH_n = \bH_{n, q,\tau}$ is the (unital, associative) algebra over~$\C$ generated by $T_k$ ($1 \leq k \leq n-1$) and $X_i^{\pm 1}$, $Y_i^{\pm 1}$ ($1 \leq i \leq n$) subject to the following relations:
\begin{alignat}{2}
    &(T_k-\tau)(T_k +\tau^{-1}) = 0, && \label{eqn: Hecke relations} 
    \\
    &T_l T_{l+1} T_l = T_{l+1} T_l T_{l+1}, \qquad \quad  &&[T_k, T_l] = 0 \textnormal{ if } |k-l| > 1,  \qquad (1 \leq l \leq n-2) \label{eqn: braid relations} 
    \\
    &T_kX_kT_k = X_{k+1},  && [T_k, X_i] = 0 \textnormal{ for } i \neq k, k+1, \label{eqn: T_k and X_i}
    \\
    &T_k^{-1} Y_k T_k^{-1} = Y_{k+1},  && [T_k, Y_i] = 0 \textnormal{ for } i \neq k, k+1, \label{eqn: T_k and Y_i}
    \\
    &\tY X_i = q X_i \tY,  && \nonumber \\ 
    &Y_2^{-1} X_1 Y_2 X_1^{-1} = T_1^2, && \nonumber
\end{alignat}
and the Laurent relations for $X_i^{\pm 1}, \ Y_i^{\pm 1}$ (that is, $X_iX_i^{-1} = X_i^{-1}X_i = 1$, $[X_i, X_j] = 0, \ 1 \leq j \leq n$, and similarly for  $Y_i^{\pm 1}$),
where in the above $\tY \coloneqq \prod_{i=1}^n Y_i$. 

Let us introduce the following shorthand notation, which is used throughout the paper:
\begin{align*}
    &T_{ij}^+ \coloneqq \begin{cases}
        T_i T_{i+1} \cdots T_j \textnormal{ if } i \leq j, \\
        1 \textnormal{ if } i > j,
    \end{cases}
    \qquad 
    (T^{-1})_{ij}^+ \coloneqq \begin{cases}
        T_i^{-1} T_{i+1}^{-1} \cdots T_j^{-1} \textnormal{ if } i \leq j, \\
        1 \textnormal{ if } i > j,
    \end{cases} \\
    &T_{ij}^- \coloneqq \begin{cases}
        T_i T_{i-1} \cdots T_j \textnormal{ if } i \geq j, \\
        1 \textnormal{ if } i < j,
    \end{cases}
    \qquad 
    (T^{-1})_{ij}^- \coloneqq \begin{cases}
        T_i^{-1} T_{i-1}^{-1} \cdots T_j^{-1} \textnormal{ if } i \geq j, \\
        1 \textnormal{ if } i < j,
    \end{cases} 
\end{align*}
and 
\begin{align*}
    \cT\coloneqq T^-_{n-1,1}T^+_{1,n-1},
\end{align*}
which is a Jucys--Murphy element.
Relations \eqref{eqn: T_k and Y_i} of the DAHA imply for all $1 \leq i \leq n$ that
\begin{equation*}
    Y_i = T^+_{i,n-1} Y_n T^-_{n-1,i}, \qquad X_i = (T^{-1})^+_{i,n-1} X_n (T^{-1})^-_{n-1,i}.
\end{equation*}

As in \cite[(1.4.57)]{Cherednik}, let $\pi = Y_1^{-1} T_{1,n-1}^+$. It follows that
\begin{equation}\label{eqn: Y_i in terms of pi}
    Y_i = T_{i,n-1}^+ \pi^{-1} (T^{-1})^+_{1,i-1}
\end{equation}
for all $1 \leq i \leq n$. 

The algebra $\bH_n$ admits a faithful polynomial representation on the space of (Laurent) polynomials $\C[X_1^{\pm 1}, \dots, X_n^{\pm 1}]$, on which it acts by difference-reflection operators~\cite[p.~101]{Cherednik}. In this representation, the generators $X_i^{\pm 1}$ act by multiplication, 
\begin{equation*}
    \pi^{-1}(X_1^{a_1} X_2^{a_2} \cdots X_n^{a_n}) \coloneqq q^{a_1}X_1^{a_2} \cdots X_{n-1}^{a_n} X_n^{a_1} \qquad (a_i \in \Z),    
\end{equation*}
and the generators $T_k$ act via the Demazure--Lusztig operators, 
\begin{equation}
    T_k \mapsto \tau s_k + \frac{\tau - \tau^{-1}}{X_kX_{k+1}^{-1} - 1}(s_k - 1) = \frac{\tau X_k - \tau^{-1}X_{k+1}}{X_k-X_{k+1}}s_k - \frac{(\tau - \tau^{-1})X_{k+1}}{X_k - X_{k+1}}, \label{eqn: action of T_k}  
\end{equation}
where $s_k = (k, k+1) \in \fS_n$ (symmetric group) acts by interchanging $X_k$ and $X_{k+1}$.  
The above action of $\pi^{-1}$ means that in this representation 
\begin{equation}\label{eqn: action of pi}
    \pi^{-1} = t_n s_{n-1} \cdots s_2 s_1,
\end{equation}
where $t_n$ is the $q$-shift in the variable $X_n$.
The action of elements $Y_i$ follows from formula~\eqref{eqn: Y_i in terms of pi}. They are called Cherednik operators.
By relation~\eqref{eqn: Hecke relations}, $T_k^{-1} = T_k + \tau^{-1} - \tau$, hence 
\begin{equation}
    T_k^{-1} \mapsto \frac{\tau X_k - \tau^{-1}X_{k+1}}{X_k-X_{k+1}}s_k - \frac{(\tau - \tau^{-1})X_k}{X_k - X_{k+1}}. \label{eqn: action of T_k inverse}  
\end{equation}

The DAHA has a trigonometric degeneration $\bH_n^{\trig}$ with generators $s_k$ ($1 \leq k \leq n-1$), $X_i^{\pm 1}$, and Cherednik's trigonometric Dunkl operators $y_i$ ($1 \leq i \leq n$) \cite{Ch'91} subject to relations obtained by formally putting  
\begin{align}\label{eqn: trigonometric degeneration}
    Y_i = e^{h y_i}, \quad q = e^h, \quad \tau = e^{-h c/2}, \quad T_k = s_ke^{-h c s_k/2} \qquad (c \in \C, \ h \textnormal{ a formal variable}), 
\end{align}
imposing the relations of the DAHA $\bH_n$, expanded around $h=0$, and identifying the relations that this gives modulo $h$. In particular, the elements $s_k$ satisfy the Coxeter relations of the simple transpositions $(k,k+1) \in \fS_n$. 

The trigonometric DAHA $\bH_n^{\trig}$ has a faithful polynomial representation on $\C[X_1^{\pm 1}, \dots, X_n^{\pm 1}]$ in which $X_i^{\pm 1}$ and $s_k$ act as above, and $y_i$ can be defined to act as
\begin{align}\label{eqn: Cherednik's Dunkls}
      X_i \partial_{X_i} - \sum_{j \neq i}^n \frac{c X_i}{X_i-X_j}(1-s_{ij}) - c\sum_{j > i}^n s_{ij} = X_i y_i^{\rat} - c\sum_{j > i}^n s_{ij}, 
\end{align} 
where $y_i^{\rat}$ are the \emph{rational} Dunkl operators~\cite{Dunkl}, which are commuting and equivariant (that is, $w y_i^{\rat} = y_{w(i)}^{\rat}w$ for all $w \in \fS_n$).
The elements $y_i$ commute but are not equivariant.

\section{Endomorphisms $\theta$, $\theta'$}\label{sec: endos}

The DAHA $\bH_n$ admits a well-known action of the Artin braid group on three strands $B_3 = \langle \rho, \rho' \mid \rho \rho' \rho = \rho' \rho \rho' \rangle$ by algebra automorphisms, determined by the following assignments (cf.~\cite{Cherednik})
\begin{alignat}{3}
    &\rho \colon \, T_k \mapsto T_k, && Y_i \mapsto Y_i, && X_i \mapsto (T^{-1})_{i, n-1}^+ Y_n^{-1}X_n (T^{-1})_{n-1,i}^-, \label{eqn: rho}  \\
    &\rho' \colon \, T_k \mapsto T_k, \qquad &&X_i \mapsto X_i, \qquad &&Y_i \mapsto T_{i,n-1}^+ X_n Y_n T_{n-1,i}^- \label{eqn: rho'}
\end{alignat}
(we denote the maps representing the action of the generators $\rho$, $\rho'$ of $B_3$ by the same notation as the generators themselves).
The maps $\rho$ and $\rho'$ are related by Cherednik's anti-automorphism $\varphi$ of the DAHA $\bH_n$ defined by \cite[Theorem~1.4.8]{Cherednik}:
\begin{equation}\label{eqn: FT}
    \varphi \colon T_k \mapsto T_k, \qquad X_i \mapsto Y_i^{-1}, \qquad Y_i \mapsto X_i^{-1}.
\end{equation}
Namely, we have $\rho' = \varphi \circ \rho^{-1} \circ \varphi$. On the spherical subalgebra $\bS \bH_n$ of the DAHA, this action becomes an action of $SL_2(\Z)$, which is a quotient of $B_3$, namely $(\rho \rho' \rho)^4|_{\bS \bH_n} = \id_{\bS\bH_n}$.

In~\cite[Proposition 6.1]{Feigin_2023}, we proved the following statement.

\begin{prop}\label{prop: 6.1}
    Let $f(z) \in \C[z, z^{-1}]$ be an arbitrary single-variable Laurent polynomial. There exists an algebra endomorphism $\theta_f$ of the subalgebra 
$\bH_n^{X,-} \coloneqq \langle T_k, Y_i^{\pm 1}, X_i^{-1} \mid 1 \leq i \leq n, \, 1 \leq k  \leq n-1 \rangle \subset \bH_n$
    determined by 
    \begin{equation*}
        \theta_f \colon \, T_k \mapsto T_k, \quad Y_i \mapsto Y_i, \quad X_i^{-1} \mapsto T_{i, n-1}^+ X_n^{-1} f(Y_n) T_{n-1, i}^-.
    \end{equation*}
\end{prop}

In particular, this means $\theta_f$ preserves the commutativity of the elements $X_i^{-1}$ --- a proof of this property can be made by an argument that appeared already earlier in~\cite{BEF} and which uses the functional representation of the DAHA. The proof that~$\theta_f$ preserves all of the relations in~$\bH_n^{X,-}$ was done in~\cite{Feigin_2023} by a direct computation.
 The commuting elements $\{\theta_f(X_i^{-1})\}_{i=1}^n$ were used to construct difference integrable systems, including a system related to a particular limit of the Hamiltonian~\eqref{eqn: VD-E op}; also, for a particular choice of $f$, they were used in the construction of a special subalgebra of $\bH_n$ with a close connection to the Drinfeld--Jimbo quantum group $U_q(\fgl_n)$ \cite{Feigin_2023}.

We note that $\theta_f$ is a generalisation of $\rho|_{\bH_n^{X,-}}$; the latter corresponds to $f(z) = z$, as can be seen from~\eqref{eqn: rho}, and moreover, for any $l \in \Z$,
\begin{equation*}
    \theta_{z^l} = \rho^l|_{\bH_n^{X,-}}. 
\end{equation*}

\begin{prop}\label{prop: injectivity}
    The map $\theta_f$ for $f \neq 0$ is injective.
\end{prop}
\begin{proof}
    Let $l \in \Z$ be the maximum power of $z$ in $f(z)$ with non-zero coefficient, and denote the latter by $a_l$. From the PBW basis of the DAHA it follows that $\bH_n^{X,-}$ has a PBW basis of monomials 
    $T_w X^{\mathbf{m}} Y^{\mathbf{p}}$ with $X^{\mathbf{m}} = X_1^{m_1}\cdots X_n^{m_n}$ and $Y^{\mathbf{p}} = Y_1^{p_1} \cdots Y_n^{p_n}$, where $\{T_w \mid w \in \fS_n\}$ is the standard basis of the finite Hecke algebra with generators $T_k$, and $\mathbf{m} = (m_1, \dots, m_n) \in \Z_{\leq 0}^n$, $\mathbf{p} = (p_1, \dots, p_n) \in \Z^n$. We have
    \begin{equation}\label{eqn: theta on PBW}
        \theta_f(T_w X^{\mathbf{m}} Y^{\mathbf{p}}) = a_l^{- |\mathbf{m}|} \rho^l(T_w X^{\mathbf{m}} Y^{\mathbf{p}}) + \dots,
    \end{equation}
    where $|\mathbf{m}| \coloneq \sum_{i=1}^n m_i$, and the right-hand side of~\eqref{eqn: theta on PBW}, expanded in the PBW basis, is a linear combination of terms of the form $T_{w'} X^{\mathbf{m'}} Y^{\mathbf{p'}}$ with $|\mathbf{m'}|=|\mathbf{m}|$ and such that the terms corresponding to $\dots$ each have $|\mathbf{p'}|$ strictly smaller than those in the expansion of the ``leading part'' $\rho^l(T_w X^{\mathbf{m}} Y^{\mathbf{p}})$, for which $|\mathbf{p'}| = |\mathbf{p}| - l|\mathbf{m}|$. Thus the images~\eqref{eqn: theta on PBW} of different PBW monomials under $\theta_f$ are linearly independent because their leading parts are independent due to injectivity of $\rho^l$. The claim follows.
\end{proof}

Via conjugation by Cherednik's anti-involution $\varphi$~\eqref{eqn: FT}, we obtain as a corollary of Proposition~\ref{prop: 6.1} also the following map, which should be compared with $\rho'$~\eqref{eqn: rho'}.

\begin{corollary}\label{cor: theta'}
    For any $f(z) \in \C[z, z^{-1}]$, there exists an algebra endomorphism $\theta_f'$ of the subalgebra 
$\bH_n^{Y,+} \coloneqq \langle T_k, X_i^{\pm 1}, Y_i \mid 1 \leq i \leq n, \, 1 \leq k  \leq n-1 \rangle \subset \bH_n$
    determined by 
    \begin{equation*}
        \theta_f' \colon \, T_k \mapsto T_k, \quad X_i \mapsto X_i, \quad Y_i \mapsto T_{i, n-1}^+ f(X_n) Y_n T_{n-1, i}^-.
    \end{equation*}
That is, $\theta'_{f(z)} = \varphi \circ \theta_{f(z^{-1})} \circ \varphi$. The map $\theta'_f$ for $f \neq 0$ is injective.
\end{corollary}

In particular, $\{\theta'_f (Y_i)\}_{i=1}^n$ is a commutative family for any fixed choice of~$f$. 
Notice that if $f = \sum_{i \in \Z_{\geq 0}}a_i z^{-i} \in \C[z^{-1}]$, then $\theta'_f (Y_i)$ belongs to the domain $\bH_n^{X,-}$ of $\theta_g$ for any $g = \sum_{i \in \Z}b_i z^i \in \C[z,z^{-1}]$, giving a commutative family $\{\left(\theta_{g} \circ\theta'_{f} \right)(Y_i) \}_{i=1}^n$ with 
\begin{equation}\label{eqn: step 2}
  \left(\theta_{g} \circ\theta'_{f} \right)(Y_n) = \sum_{i \in \Z_{\geq 0}} a_i \left( X_n^{-1} \sum_{j \in \Z} b_j Y_n^j \right)^i Y_n.
\end{equation}
Depending on the choice of $g$, it might happen that $\left(\theta_{g} \circ\theta'_{f} \right)(Y_i)$ lies in the domain of some $\theta'_h$ (for instance, if $i_{max} \coloneqq \max \{i \mid a_i \neq 0  \} = 1$ and $b_j  =0$ for $j \leq -2$, then \eqref{eqn: step 2} lies in the domain of $\theta'_h$ for any $h$; same when $i_{max}$ is not necessarily $1$ but $b_j = 0$ for all $j < 0$, i.e., $g \in \C[z]$), and so forth. Thus, it is under some circumstances possible to repeatedly compose the actions of $\theta$ and $\theta'$ to obtain more complicated families of commuting elements. Compare this with the maps $\rho$ and $\rho'$, whose compositions are always well-defined (as they are both defined on the whole DAHA).

One could, in principle, restrict themselves to the subalgebra $\bH_n^{X,-} \cap \bH_n^{Y,+} = \langle T_k, X_i^{-1}, Y_i \rangle$ and consider just $\{\theta_f\}_{f \in \C[z]}$ and $\{\theta'_f\}_{f \in \C[z^{-1}]}$, whose compositions 
would then always be well-defined, but as we will see below, in order to obtain systems such as~\eqref{eqn: VD-E op}, we do something more general.

In the next section, we use combinations of $\theta$ and $\theta'$ to construct 
integrable difference operators, known and new, using the polynomial representation of the DAHA.
Note that $\theta_f \circ \theta_g = \theta_{fg}$ and $\theta'_f \circ \theta'_g = \theta'_{fg}$ for any $f, g \in \C[z,z^{-1}]$, and that 
$\theta_f(X_i^{-1}) = (\theta_{z^{-1}f} \circ \theta'_{z^{-1}})(Y_i)$. Thus, when combining the actions of $\theta$ and $\theta'$ to produce new commuting families of ``twisted versions'' of Cherednik elements $Y_i$, it will be sufficient for us to consider compositions of the following form (when well-defined)
$$D_i \coloneqq (\cdots \theta'_{f_3} \theta_{f_2} \theta'_{f_1})(Y_i).$$  
Using Propositions~\ref{prop: 6.1} and~\ref{prop: injectivity} and Corollary~\ref{cor: theta'}, we get the following.

\begin{prop}\label{prop: alg indep}
    If all $f_j$ in the definition of $D_i$ are non-zero, then the algebra generated by all $T_k$ and $\{D_i\}_{i=1}^n$ is isomorphic to the positive part of an affine Hecke algebra, namely to the subalgebra $\langle T_k, Y_i \mid 1 \leq i \leq n, \, 1 \leq k  \leq n-1 \rangle \subset \bH_n$. In particular, for any algebraic basis $p_1, \ldots, p_n \in  \C[X_1, \ldots, X_n]^{\fS_n}$, the elements $p_i(D_1, \ldots, D_n)$ are algebraically independent. 
\end{prop}

\begin{remark}
  For any $f \in \C[z,z^{-1}]$,
  conjugating $\theta_{f(z^{-1})}$ and $\theta'_{f(z^{-1})}$ by the DAHA automorphism~$h$ from~\cite[Remark 4.2]{Feigin_2023}, we also get respectively an algebra endomorphism
  of $\bH_n^{X,+} \coloneqq \langle T_k, Y_i^{\pm 1}, X_i \mid 1 \leq i \leq n, \, 1 \leq k  \leq n-1\rangle$ given by
  \begin{equation*}
       T_k \mapsto T_k, \quad Y_i \mapsto Y_i, \quad X_i \mapsto T_{i-1, 1}^- X_1 f(Y_1) T_{1, i-1}^+,
  \end{equation*}
  and algebra endomorphism
  of $\bH_n^{Y,-} \coloneqq \langle T_k, X_i^{\pm 1}, Y_i^{-1} \mid 1 \leq i \leq n, \, 1 \leq k  \leq n-1\rangle$ given by
  \begin{align}\label{eqn: theta' counterpart}
       T_k \mapsto T_k, \quad X_i \mapsto X_i, \quad Y_i^{-1} \mapsto T_{i-1, 1}^- f(X_1)Y_1^{-1} T_{1, i-1}^+. 
  \end{align}

  One can also define $\theta'_f$ more generally, by enlarging the domain to the DAHA localised in the $X$-variables, $\bH^{\mathrm{loc}}_n$, generated by rational functions $g(X) \in \C(X_1, \dots, X_n)$, $w \in \fS_n$, and the $q$-shift operators $t_i^{\pm 1}$ ($1 \leq i \leq n$). Namely, for every single-variable rational function $f \in \C(z)$, there is an algebra automorphism $\bH^{\mathrm{loc}}_n \to \bH^{\mathrm{loc}}_n$ given by 
  \begin{equation*}
      w \mapsto w, \quad g(X) \mapsto g(X), \quad t_i \mapsto f(X_i) t_i, \quad t_i^{-1} \mapsto t_i^{-1} f(X_i)^{-1}, 
  \end{equation*}
  which for $f \in \C[z,z^{-1}]$ coincides on $\bH_n^{Y,+}$ with $\theta'_f$ from before, and for $1/f \in \C[z,z^{-1}]$ coincides on $\bH_n^{Y,-}$ with the map~\eqref{eqn: theta' counterpart} with $f(X_1)$ replaced by $f(q^{-1}X_1)^{-1}$.   
\end{remark}

\section{Commutative subalgebras of DAHA and difference operators}\label{sec: commutative subalgs}
For any difference-reflection operator $\sD$ on $\C[X_1^{\pm 1}, \dots, X_n^{\pm 1}]$ of the form
\begin{equation*}
    \sD = \sum_{\substack{ \mathbf{k} \in \Z^n, \, w \in \fS_n}} g_{\mathbf{k},w} t_1^{k_1} \cdots t_n^{k_n} w, \qquad g_{\mathbf{k},w} \in \C(X_1, \dots, X_n),
\end{equation*}
$\mathbf{k} = (k_1, \dots, k_n)$
(for instance, the action of any element of the DAHA $\bH_n$ in the polynomial representation can be written in that form), the operator $\Res(\sD)$ is defined by
\begin{equation*}
    \Res(\sD) \coloneqq \sum_{\substack{ \mathbf{k} \in \Z^n, \, w \in \fS_n}} g_{\mathbf{k},w} t_1^{k_1} \cdots t_n^{k_n}. 
\end{equation*}
Thus, $\Res(\sD)$ is a difference operator with rational coefficients in the $X$-variables, whose action on elements of the subspace of symmetric group invariants $\C[X_1^{\pm 1}, \dots, X_n^{\pm 1}]^{\fS_n}$ is identical to that of~$\sD$. Hence, if the latter preserves this space, then so does~$\Res(\sD)$. 

In the next three lemmas, we recall a few standard properties of the DAHA.

\begin{lemma}\label{lem: invariants preservation}
    If an element $D \in \bH_n$ commutes with $T_k$ for all $k$, then the action of $D$ in the polynomial representation preserves the subspace $\C[X_1^{\pm 1}, \dots, X_n^{\pm 1}]^{\fS_n}$, and $\Res(D)$ is an $\fS_n$-invariant operator on $\C[X_1^{\pm 1}, \dots, X_n^{\pm 1}]$ (that is, $w \Res(D) w^{-1} = \Res(D)$ for all $w \in \fS_n$).
\end{lemma}

\begin{lemma}\label{lem: centre of AHA}
    All elements of the subalgebras $\C[X_1^{\pm 1}, \dots, X_n^{\pm 1}]^{\fS_n}$ and $\C[Y_1^{\pm 1}, \dots, Y_n^{\pm 1}]^{\fS_n}$ of the DAHA $\bH_n$ commute with $T_k$ for all $k$.
\end{lemma}

\begin{lemma}\label{lem: Res commute}
    If two elements $D, D' \in \bH_n$ commute and both preserve $\C[X_1^{\pm 1}, \dots, X_n^{\pm 1}]^{\fS_n}$, then $\Res(D)$ and $\Res(D')$ are commuting $\fS_n$-invariant operators on $\C[X_1^{\pm 1}, \dots, X_n^{\pm 1}]$.  
\end{lemma}

For example, as is well known, applying $\Res(\cdot)$ to symmetric combinations of the $Y$-elements of the DAHA $\bH_n$ gives the MR operator~\eqref{eqn: MR} and quantum integrals for it~\cite{Cherednik}.

Using that the maps $\theta_f$ and $\theta'_f$ from Section~\ref{sec: endos} are homomorphisms, we get the following.
\begin{lemma}\label{lem: theta and T}
    For any $D \in \bH_n^{X,-}$, if $[T_k, D] = 0$ for some $k$, then $[T_k, \theta_f(D)] = 0$ for all $f \in \C[z, z^{-1}]$. Similarly, for any 
    $D \in \bH_n^{Y,+}$, if $[T_k, D] = 0$, then $[T_k, \theta'_f(D)] = 0$.
\end{lemma}

It follows from the preceding lemmas, together with the fact that $\theta_f$ is a homomorphism, that symmetric polynomials in the commuting elements $\{\theta_f(X_i^{-1})\}_{i=1}^n$ preserve $\fS_n$-invariants and that applying $\Res(\cdot)$ to them gives commuting difference operators. These integrable systems were considered in~\cite{Feigin_2023}, as an extension of systems considered earlier in~\cite{BEF} in the context of the cyclotomic DAHA. 
They have an interpretation as cyclotomic versions of the MR system.  
See~\cite{Feigin_2023} for a discussion of various special cases that had appeared earlier in the works of other authors.
Let us just mention here that the systems corresponding to \emph{monomial} $f$ had initially appeared (though, through a very different construction) in the work of Chalykh (in the appendix to the paper) \cite{CE}, who called them twisted MR systems. The latter are the operators that correspond to the integer-ray commutative subalgebras of Mironov--Morozov--Popolitov \cite{MMP1} mentioned in the introduction. 

Similarly, applying $\Res(\cdot)$ to symmetric polynomials in the commuting elements $\{\theta'_f (Y_i)\}_{i=1}^n$ gives an integrable system, with Hamiltonian
\begin{equation*}
    \Res\left( \sum_{i=1}^n \theta'_f (Y_i) \right) \propto \sum_{i=1}^n f(X_i) \left( \prod_{j\neq i} \frac{\tau^2 X_i - X_j}{X_i - X_j} \right)t_i,
\end{equation*}
which is a `generalised Macdonald operator' in the terminology due to Di Francesco and Kedem~\cite{DFK}, who studied them in the context of $Q$-systems.

In this paper, we explore the question of what integrable systems one can obtain by combining $\theta$ and~$\theta'$.  
Let $D_i = (\cdots \theta'_{f_3} \theta_{f_2} \theta'_{f_1})(Y_i)$, assuming it is well-defined. Note that $$D_i = T_{i, n-1}^+ D_n T_{n-1, i}^-,$$
so it suffices to compute $D_n$.
Using Lemmas~\ref{lem: invariants preservation}--\ref{lem: theta and T}, Proposition~\ref{prop: alg indep}, and that $\theta_f$, $\theta_f'$ are homomorphisms, we get the following statement.

\begin{prop}
Applying $\Res(\cdot)$ to symmetric polynomials in the commuting elements $\{D_i\}_{i=1}^n$ gives commuting $\fS_n$-invariant difference operators on $\C[X_1^{\pm 1}, \dots, X_n^{\pm 1}]$. 
If all $f_j$ in the definition of $D_i$ are non-zero, then  for generic $\tau$ an algebraic basis $p_1, \ldots, p_n \in  \C[X_1, \ldots, X_n]^{\fS_n}$ gives $n$ algebraically independent operators $\Res p_i(D_1, \ldots, D_n)$.   
\end{prop}

Rather than pursuing a classification, we develop in more detail some selected cases of integrable systems obtainable with the use of this method. 

Let us record here a lemma summarising the relations between $D_i$ and $T_k$, which follows from relations~\eqref{eqn: T_k and Y_i} and the fact that $\theta_f$, $\theta_f'$ are homomorphisms.
\begin{lemma}\label{lem: T_k and D_i}
    We have $[T_k, D_i] = 0$ for $i \neq k, k+1$, and $T_k^{-1}D_k T_k^{-1} = D_{k+1}$. 
\end{lemma}

\vspace{1em}

\subsection{Van Diejen's operator and generalisations}\label{sec: gen vD} 
One application of the above construction is to obtain an analogue of Cherednik operators for the Hamiltonian~\eqref{eqn: VD-E op}, 
and produce generalisations of it.

Consider $\theta$ and $\theta'$ associated with polynomials in $z^{-1}$ of degree at most $1$. After alternately composing them four times, we get, for arbitrary $a_1, \dots, a_8 \in \C$, the commuting elements 

\begin{equation} 
\begin{aligned}\label{eqn: almost VD-E}
  D_i &= T_{i, n-1}^+ D_n T_{n-1, i}^-, \\
  D_n &= \left(\theta_{a_7 + a_8 z^{-1}} \circ \theta'_{a_5 + a_6 z^{-1}} \circ \theta_{a_3 + a_4 z^{-1}} \circ\theta'_{a_1 + a_2 z^{-1}} \right)(Y_n)  \\ 
  &= \left(\theta_{a_7 + a_8 z^{-1}} \circ \theta'_{a_5 + a_6 z^{-1}} \right)\left((a_1 + a_2 a_3 X_n^{-1})Y_n + a_2 a_4 X_n^{-1}\right)  \\  
  &= \left(b_1 + b_2 X_n^{-1} + b_3^2 X_n^{-2}\right)Y_n + \left(b_5 X_n^{-1} + q b_6^2 X_n^{-1}\cT X_n^{-1}\right) Y_n^{-1} \\
  &\qquad + \left( b_2 b_6 b_3^{-1} + b_3b_5 b_6^{-1} \right) X_n^{-1} + b_3b_6 X_n^{-1}(1+q\cT )X_n^{-1}, \\ \
\end{aligned}
\end{equation}
(recall $\cT = T^-_{n-1,1}T^+_{1,n-1}$) where we 
used that $Y_n^{-1}X_n^{-1} = q \cT X_n^{-1}Y_n^{-1}$ (see \cite[(1.4.68)]{Cherednik}),
and we put
\begin{equation*}
    b_1 = a_1 a_5, \quad  b_2 = (a_1 a_6 + a_2a_3a_5)a_7, \quad b_3 = a_7\sqrt{a_2a_3a_6}, \quad b_5 = a_2a_4a_8, \quad  b_6 = a_8\sqrt{a_2a_3a_6}. 
\end{equation*} 
For example, to get arbitrary $b_1, b_2, b_5 \in \C$ and $b_3, b_6 \in \C^\times$, we can choose $a_2 = a_6 = a_8 = 1$ and 
\begin{equation*}
    a_1 = \frac{\left(b_2+\sqrt{b_2^2 - 4b_1b_3^2}\right)b_6}{2b_3}, \quad a_3 = b_6^2, \quad a_4 = b_5, \quad a_5 =  \frac{b_2-\sqrt{b_2^2 - 4b_1b_3^2}}{2b_3b_6}, \quad a_7 = \frac{b_3}{b_6}.
\end{equation*} 

It turns out that with~\eqref{eqn: almost VD-E} for a suitable choice of $b_j$, $\Res(\sum_{i=1}^n D_i)$ reproduces almost the full operator~\eqref{eqn: VD-E op}, however, a part of it is missing (namely, one only gets $\lim_{\tau_1 \to \infty} H$), essentially because~\eqref{eqn: almost VD-E} has no term containing $Y_n^{-1}$ but not~$X_n$. 
Therefore, let us consider the following modification $\widetilde{D}_i$ of $D_i$:
\begin{equation}\label{eqn: D tilde}
    \begin{aligned}
        &\widetilde{D}_i = D_i + b_4 Z_i, \qquad \qquad \qquad    (b_4 \in \C) \\  
        &Z_i = T_{i,n-1}^+  \cT^{-1}Y_n^{-1} T_{n-1,i}^-.
    \end{aligned}
\end{equation}
The form of the term which we added to $D_i$ was chosen in a way to ensure that $\widetilde{D}_i$ still have good commutation relations, as shown in Proposition~\ref{prop: D tilde commutators} below, even though they no longer necessarily commute (by contrast, it appears that choosing something like $Z_i = Y_i^{-1}$ or $Z_i = T_{i,n-1}^+ Y_n^{-1} T_{n-1,i}^-$ would not, in general, lead to nice relations). The key point is that $[\widetilde{D}_i, \widetilde{D}_j]$ are independent of $b_2, b_3, b_5, b_6$. Notice also that their commutators lie entirely in the finite Hecke algebra $H_n = \langle T_k \mid 1 \leq k \leq n-1 \rangle $ $\subset \bH_n$. 

\begin{remark} \label{rem: Heckman}
Compare this with Heckman's trigonometric Dunkl operators \cite{HeckmanTrig, HeckmanSurvey}, which are certain non-commuting (if $n>2$) elements $\nabla_i$ ($i=1, \dots, n$) of the trigonometric DAHA $\bH_n^{\trig}$ such that their commutators belong to the group algebra of $\fS_n$, and which have the important property that restrictions of their power sums to symmetric polynomials \emph{do} commute and give the trigonometric CM Hamiltonian and quantum integrals for it (equivalently, one can use that
$\{e_0 \nabla_n^m e_0 \}_{m \in \Z_{\geq 1}}$ pairwise commute, where $e_0 = \frac{1}{n!} \sum_{w \in \fS_n}w$ is the symmetrising idempotent of the group algebra $\C\fS_n$; here $e_0 \nabla_n^m e_0 = \frac1n \sum_{i=1}^n \nabla_i^m e_0$, which follows from the fact that $\nabla_i$ are equivariant, $w \nabla_i = \nabla_{w(i)}w$ for all $w \in \fS_n$). 

In fact, for $b_1 = -b_4 = 1$ and $a_7=a_8=0$, when $\widetilde{D}_i = Y_i - Z_i$, it directly corresponds to Heckman's Dunkl operators in the trigonometric limit. 
Indeed, consider the assignments~\eqref{eqn: trigonometric degeneration} and impose the relations of the DAHA. Then,
denoting equality up to an additive constant by~$\sim$, we have  
\begin{equation*}
    \lim_{h \to 0} \frac{Y_n - Z_n}{q-q^{-1}} = y_n - \frac{c}{2}\sum_{i=1}^{n-1}s_{in} \sim  
    \nabla_n, \qquad \qquad (s_{ij} = (i,j) \in \fS_n)
\end{equation*}
using a standard relation between Cherednik's and Heckman's Dunkl operators;
and since $Y_i - Z_i = T^+_{i,n-1}(Y_n - Z_n)T^-_{n-1,i}$, we have
\begin{equation*}
    \lim_{h \to 0} \frac{Y_i - Z_i}{q-q^{-1}} \sim s_i \cdots s_{n-1}\nabla_n s_{n-1} \cdots s_i = \nabla_i,
\end{equation*}
by equivariance. 
For other $b_1$, $b_4$, and $a_7=a_8=0$, it corresponds to an interpolation between Cherednik's and Heckman's Dunkl operators, as for this choice of parameters
\begin{equation*}
    \lim_{h \to 0} \frac{\widetilde{D}_i - (b_1 + b_4)}{q-q^{-1}} = \lim_{h \to 0} \frac{b_1Y_i + b_4Z_i - (b_1 + b_4)}{q-q^{-1}} \sim \frac{b_1+b_4}{2}y_i - b_4 \nabla_i. 
\end{equation*}
\end{remark}

\begin{prop}\label{prop: D tilde commutators}
    The elements $\widetilde{D}_i$ defined by~\eqref{eqn: D tilde}, \eqref{eqn: almost VD-E} satisfy the following commutation relations
    \begin{equation}\label{eqn: D tilde commutators}
        \begin{aligned}
            [\widetilde{D}_i, \widetilde{D}_j] = b_1 b_4 (\tau^{-1}-\tau) \bigg( T^+_{i, n-1} &(T^{-1})^-_{j-2,1}(T^{-1})^+_{1,i-1} T^-_{n-1,j}  \\
            &- T^+_{j,n-1} (T^{-1})^-_{i-1,1}(T^{-1})^+_{1,j-2} T^-_{n-1,i}\bigg)
        \end{aligned}
    \end{equation}
    for all $1 \leq i < j \leq n$.
\end{prop}
\begin{proof}
    From the construction of $D_n$~\eqref{eqn: almost VD-E} and the fact that any $\theta_f$ acts as identity on $\langle T_k, Y_i^{\pm 1} \rangle$, it follows that  
    \begin{equation}\label{eqn: E_i}
        \begin{aligned}
            & \widetilde{D}_i = \theta_{a_7 + a_8 z^{-1}}(E_i) \textnormal{ with} \\
            &E_i = F_i + b_4 Z_i,  \\
            &F_i = \left( \theta'_{a_5 + a_6 z^{-1}} \circ \theta_{a_3 + a_4 z^{-1}} \circ\theta'_{a_1 + a_2 z^{-1}} \right)(Y_i) = T^+_{i,n-1} F_n T^-_{n-1,i},  \\
            &F_n = (b_1 + c_1 X_n^{-1} + c_2 X_n^{-2})Y_n + c_3 X_n^{-1}, 
        \end{aligned}
    \end{equation}
    $c_1 = a_1a_6 + a_2a_3a_5$, $c_2 = a_2a_3a_6$, and $c_3 = a_2a_4$. We recall $b_1 = a_1 a_5$.
    Therefore, since~$\theta_f$ is an algebra homomorphism, 
    it suffices to prove that the commutator $[E_i,E_j]$ equals the right-hand side of~\eqref{eqn: D tilde commutators}.
    
    We start with the case $i=n-1$ and $j=n$. 
    Since $\theta_f$, $\theta_f'$ are homomorhisms,
    \begin{equation}
        [F_i, F_j] = 0 \label{eqn: [F_i, F_j] = 0}
    \end{equation}
    for arbitrary $b_1, c_1, c_2, c_3 \in \C$.
    Therefore, we have
    \begin{equation}\label{I}
        [E_{n-1}, E_n] = b_4 [F_{n-1},  Z_n] + b_4[Z_{n-1}, F_n + b_4 Z_n].
    \end{equation}
    Since relation~\eqref{eqn: [F_i, F_j] = 0} holds for any $b_1$, it holds for $b_1 = 0$. In other words, we also have
    \begin{equation}\label{eqn: [F_i, F_j] = 0 at b_1=0}
        [F_i - b_1 Y_i, F_j - b_1 Y_j] = 0.
    \end{equation} 
    Here comes the key part, which was the reason for the choice of the term added to~$D_i$ in~\eqref{eqn: D tilde} above. We have
    \begin{equation}
    \begin{aligned}\label{eqn: opposite F_n}
       &\left( (\rho')^{-1} \circ \theta_{c_2 + c_3z^{-1} +qb_4 z^{-2}} \circ \theta'_{c_1 + z^{-1}} \right)(Y_n) \\
       &\qquad = (c_1 X_n^{-1} + c_2 X_n^{-2})Y_n + c_3 X_n^{-1} + b_4 Z_n \\ 
       &\qquad = F_n - b_1 Y_n + b_4 Z_n,
    \end{aligned}
    \end{equation}
    where we used that $(\rho')^{-1}(Y_n^{\pm 1}) = (X_n^{-1} Y_n)^{\pm 1}$ and $X_n^{-1}Y_n^{-1}X_n = q^{-1}\cT^{-1}Y_n^{-1}$.
    Thus, the commutativity of $Y_{n-1}$, $Y_n$,  and the fact that $\rho'$, $\theta_f$, $\theta_f'$ are homomorphisms implies that
    \begin{align*}
        0 &= [F_{n-1} - b_1 Y_{n-1} + b_4 Z_{n-1}, F_n - b_1 Y_n + b_4 Z_n]  \\
          &\stackrel{\eqref{eqn: [F_i, F_j] = 0 at b_1=0}}{=} 
          b_4[F_{n-1} - b_1 Y_{n-1}, Z_n] + b_4[Z_{n-1}, F_n - b_1 Y_n + b_4 Z_n].
    \end{align*}
    Combining this with \eqref{I}, we get
    \begin{align}
        [E_{n-1}, E_n] &= b_1b_4 \left([Y_{n-1}, Z_n] + [Z_{n-1}, Y_n] \right) \nonumber \\
                       &= b_1b_4 (\tau^{-1} -\tau) \left[T_{n-1}, \, (T^{-1})^-_{n-2,1}(T^{-1})^+_{1,n-2} \right] \label{eqn: E n-1 En}
    \end{align}
    with the second equality obtained by a direct calculation in the DAHA using relations~\eqref{eqn: Hecke relations} and~\eqref{eqn: T_k and Y_i}.
    This finishes the proof of the proposition in the case of $i=n-1$ and $j=n$. 

    Lemma~\ref{lem: T_k and D_i} applies to $F_i$, and the same relations with the elements $T_k$ hold also for 
    \begin{equation}\label{eqn: G ito thetas}
        Z_i = \left( (\rho')^{-1} \circ \theta_{qz^{-2}} \circ \theta'_{z^{-1}} \right)(Y_i),
    \end{equation}
    for analogous reasons, and hence also for $E_i$ (and $\widetilde{D}_i$).
    Thus, for any $1 \leq i < j \leq n$, we get
    \begin{align*}
        [E_i, E_j] &= \left[ E_i, T^+_{j, n-1}E_n T^-_{n-1,j}  \right] =  T^+_{j, n-1} [E_i, E_n]T^-_{n-1,j} \\
                   &= T^+_{j, n-1} T^+_{i, n-2} [E_{n-1}, E_n] T^-_{n-2,i}T^-_{n-1,j} 
    \end{align*}
    and the proof is completed using~\eqref{eqn: E n-1 En} and~\cite[Corollary 4.4 (i), (iii)]{Feigin_2023}.
\end{proof}

As mentioned in the preceding proof, $\widetilde{D}_i$ have the same relations with $T_k$ as $D_i$ do (which are given in Lemma~\ref{lem: T_k and D_i}), which follows from~\eqref{eqn: G ito thetas}. Let us record this in the following lemma.
\begin{lemma}\label{lem: T_k and D tilde}
    We have $[T_k, \widetilde{D}_i] = 0$ for $i \neq k, k+1$, and $T_k^{-1}\widetilde{D}_k T_k^{-1} = \widetilde{D}_{k+1}$.
\end{lemma}

The next lemma gives an alternative way to express $\widetilde{D}_i$, proved by a straightforward calculation using the definitions~\eqref{eqn: almost VD-E}, \eqref{eqn: D tilde} and relations~\eqref{eqn: T_k and X_i}, \eqref{eqn: T_k and Y_i}, and it provides further indication that the choice of the elements $Z_i$ above is natural. 

\begin{lemma}\label{lem: alt expr D tilde}
    Let $(Y_1')^{-1} = Y_1^{-1} T^+_{1,n-1} T^-_{n-1,1}$. Then 
    
    \begin{align*}
        \widetilde{D}_i &= T^+_{i,n-1}\left(b_1 + b_2 X_n^{-1} + b_3^2 X_n^{-2}\right)Y_n T^-_{n-1,i}  \\
        &\qquad + (T^{-1})^-_{i-1,1}\left(b_4 + b_5 X_1^{-1} + q b_6^2 X_1^{-2}\right) (Y_1')^{-1} (T^{-1})^+_{1,i-1} \\
        &\qquad + \left( b_2 b_6 b_3^{-1} + b_3b_5 b_6^{-1} \right) X_i^{-1} + b_3b_6 T^+_{i,n-1}X_n^{-2}T^-_{n-1,i} + qb_3b_6 (T^{-1})^-_{i-1,1}X_1^{-2}(T^{-1})^+_{1,i-1}. \\
    \end{align*}
\end{lemma}

Assume now that $\tau \in \C^\times$ is such that 
the idempotent
Hecke symmetriser
$$e = \frac{1}{\sum_{w \in \fS_n} \tau^{2\ell(w)}} \sum_{w \in \fS_n} \tau^{\ell(w)}T_w,$$
is well-defined,
where $\ell$ denotes Coxeter length of a symmetric group element and $\{T_w \mid w \in \fS_n\}$ is the standard basis of the finite Hecke algebra $H_n$. 
The denominator can be also written as 
\begin{equation*}
    \sum_{w \in \fS_n} \tau^{2\ell(w)} = \prod_{i=1}^{n-1} \left( \sum_{j=0}^i \tau^{2j} \right).
\end{equation*}
By Proposition~\ref{prop: D tilde commutators}, $\widetilde{D}_i$ have the property that $[\widetilde{D}_i, \widetilde{D}_j] \in (1-e)H_n$, since $e[\widetilde{D}_i, \widetilde{D}_j] = 0$ because $e T_k = \tau e$ for all $k$.

Our aim is to show that $\{e \widetilde{D}_n^m e\}_{m \in \Z_{\geq 1}}$ is a commutative family inside the spherical DAHA $\bS \bH_n = e\bH_ne$, hence $\Res(e \widetilde{D}_n^m e)$ gives commuting $\fS_n$-invariant difference operators by Lemma~\ref{lem: Res commute}. We then show that for a choice of~$b_j$, 
$\mathrm{Res} (e\widetilde{D}_n e)$ is proportional to $H$ \eqref{eqn: VD-E op}. 
The idea is to use that the relations in Proposition~\ref{prop: D tilde commutators}, Lemma~\ref{lem: T_k and D tilde} satisfied by $\widetilde{D}_i$, $T_k$ are independent of $b_2, b_3, b_5, b_6$, and that in the case $b_2 = b_3 = b_5 = b_6 = 0$ (corresponding, e.g., to $a_7 = a_8 = 0$), when $\widetilde{D}_i = b_1 Y_i + b_4 Z_i$, the elements $\{e \widetilde{D}_n^m e\}_{m \in \Z_{\geq 1}}$ trivially commute, since they belong to the spherical subalgebra of an affine Hecke algebra (AHA) $e \cH_n e$, which is commutative, where 
$\cH_n = \langle T_k, Y_i^{\pm 1} \rangle \subset \bH_n$.

\begin{theorem}\label{thm: commutativity for VD-E}
    With definitions~\eqref{eqn: almost VD-E}--\eqref{eqn: D tilde}, the elements $\{e \widetilde{D}_n^m e\}_{m \in \Z_{\geq 1}}$ pairwise commute.
\end{theorem}

\begin{proof}
    If $b_1 = 0$, then from Proposition~\ref{prop: D tilde commutators} and Lemma~\ref{lem: T_k and D tilde}, we get that there is an algebra homomorhpism $\psi$ from the positive part of the AHA $\cH_n^+ = \langle T_k, Y_i \rangle$ (which has a presentation with relations~\eqref{eqn: Hecke relations}--\eqref{eqn: T_k and Y_i} and $[Y_i, Y_j] = 0$) into $\bH_n$ given by $\psi \colon T_k \mapsto T_k$, $Y_i \mapsto \widetilde{D}_i$. Hence, the claim follows trivially from the commutativity of $e\cH_n e$. Thus, let us assume $b_1 \neq 0$. 
    
    Consider the subalgebra $\cA_0$ of $\cH_n$ generated by all $T_k$ and $\widetilde{D}_i^{(0)} \coloneqq b_1 Y_i + b_4 Z_i$ (which are~$\widetilde{D}_i$ with $b_2 = b_3 = b_5 = b_6 = 0$). Relations~\eqref{eqn: Hecke relations}, \eqref{eqn: braid relations}, and the relations obtained by applying Proposition~\ref{prop: D tilde commutators} and Lemma~\ref{lem: T_k and D tilde} to $\widetilde{D}_i^{(0)}$ enable one to show that $\cA_0$ is the linear span of monomials of the form 
    \begin{equation}\label{eqn: basis of cA}
        T_w (\widetilde{D}_1^{(0)})^{m_1} \cdots (\widetilde{D}_n^{(0)})^{m_n} \qquad \qquad  (w \in \fS_n, \ m_i \in \Z_{\geq 0}).
    \end{equation}
    
    The AHA $\cH_n$ has (for any $\tau \in \C^\times$) a PBW basis of monomials 
    \begin{equation*}
        T_w Y_1^{m_1} \cdots Y_n^{m_n} \qquad \qquad (w \in \fS_n, \ m_i \in \Z).
    \end{equation*}
    By expanding \eqref{eqn: basis of cA} in this basis, we get that the monomials \eqref{eqn: basis of cA} are linearly independent, and hence give a PBW-type basis for the algebra $\cA_0$. Indeed, we have  
    \begin{equation*}
        T_w (\widetilde{D}_1^{(0)})^{m_1} \cdots (\widetilde{D}_n^{(0)})^{m_n} = b_1^{m_1 + \cdots + m_n} T_w Y_1^{m_1} \cdots Y_n^{m_n} + \ldots,
    \end{equation*}
    where $\ldots$ denotes a linear combination of terms $T_{w'} Y_1^{m_1'} \cdots Y_n^{m_n'}$ with $\sum_{i=1}^n m_i' < \sum_{i=1}^n m_i$, i.e., strictly smaller sum of exponents on $Y$'s than in the above ``leading term''. Thus a non-trivial linear dependence between monomials~\eqref{eqn: basis of cA} would contradict the independence of their leading terms.

    It follows that the algebra $\cA_0$ admits a presentation with relations~\eqref{eqn: Hecke relations},~\eqref{eqn: braid relations}, and the relations coming from Proposition~\ref{prop: D tilde commutators} and Lemma~\ref{lem: T_k and D tilde} applied to $\widetilde{D}_i^{(0)}$. By Proposition~\ref{prop: D tilde commutators} and Lemma~\ref{lem: T_k and D tilde} applied to $\widetilde{D}_i$, we can thus define an algebra homomorphism $\phi\colon \cA_0 \to \bH_n$ by $T_k \mapsto T_k$, $\widetilde{D}_i^{(0)} \mapsto \widetilde{D}_i$. 
    The commutativity of 
    $e \widetilde{D}_n^m e = \phi(e (\widetilde{D}_n^{(0)})^{m} e)$ therefore follows from the commutativity of $\{e (\widetilde{D}_n^{(0)})^{m} e\}_{m \in \Z_{\geq 1}} \subset e\cH_n e$.
\end{proof}

Using Lemma~\ref{lem: Res commute}, we get the following corollary.

\begin{corollary}\label{cor: invariance}
    With definitions~\eqref{eqn: almost VD-E}--\eqref{eqn: D tilde},
    $\{\Res(e \widetilde{D}_n^m e) \}_{m \in \Z_{\geq 1}}$ is a set of commuting $\fS_n$-invariant difference operators on $\C[X_1^{\pm 1}, \dots, X_n^{\pm 1}]$. 
\end{corollary}

Let $\cA$ be the subalgebra of $\bH_n$ generated by all $T_k$ and $\widetilde{D}_i$. Then the proof of Theorem~\ref{thm: commutativity for VD-E} shows, in fact, 
that the whole spherical subalgebra $e \cA e$ is commutative, and applying $\Res(\cdot)$ to its elements gives commuting difference operators. 

Moreover, for $b_1 \neq 0$, we have in the proof of Theorem~\ref{thm: commutativity for VD-E} a surjective map $\phi \colon \cA_0 \to \cA$, which admits a left inverse $\theta_0$, so it is also injective, implying $\cA_0 \cong \cA$, and we get as another corollary the following statement. 
\begin{prop}\label{prop: flat deformation}
    The subalgebra $\cA \subset \bH_n$ generated by all $T_k$ and $\widetilde{D}_i$ is for $b_1 \neq 0$
    a flat deformation 
    of the positive part of the AHA $\cH_n^+ = \langle T_k, Y_i \rangle$. The algebra $\cA$ is filtered with $\deg T_k = 0$ and $\deg \widetilde{D}_i = 1$, and the associated graded algebra is $\gr \cA \cong \cH_n^+$.
\end{prop}
Similarly, in the case when $b_1 = 0$, one can show that the map $\psi$ from the first paragraph of the proof of Theorem~\ref{thm: commutativity for VD-E} is injective provided that $\widetilde{D}_n \neq 0$, which means that in that case $\cA \cong \cH_n^+$. Indeed, putting $g=c_2+c_3z^{-1}+qb_4z^{-2}$ and $h=a_7+a_8z^{-1}$, it follows from~\eqref{eqn: opposite F_n} that 
\begin{equation*}
    \psi=\theta_h\circ(\rho')^{-1}\circ\theta_g \circ\theta'_{c_1+z^{-1}}.
\end{equation*}
If both $g$ and $h$ are nonzero, injectivity of $\psi$ follows from Proposition~\ref{prop: injectivity} and Corollary~\ref{cor: theta'}.
If $h=0$, we have $\widetilde D_i = b_4 Z_i$, so we can use~\eqref{eqn: G ito thetas}. If $g=0$ and $h\ne0$, we have $\psi=\theta_h\circ\theta'_{c_1z^{-1}}$, where $c_1\ne0$ by assumption. This covers all the cases.

Under that isomorphism $\cA \cong \cH_n^+$, the elements $I_m \coloneqq e \widetilde{D}_n^m e$ are images of $eY_n^me$, the first $n$ of which freely generate $e \cH_n^+e$ (see~\eqref{morse:series}). While for $b_1 \neq 0$, $eY_n^me$ correspond  to the leading symbols of $I_m$ in the filtration of Proposition~\ref{prop: flat deformation}. Thus we get for any $b_1$ the following.

\begin{prop}
    Elements $I_1, \dots, I_n$ generate the commutative algebra $e \cA e$. Provided that $\widetilde{D}_n \neq 0$, they generate it freely, and
    in particular, the operators $\{\Res(I_m) \}_{m=1}^n$ are algebraically independent.
\end{prop}

We now compute the Hamiltonian corresponding to the integrable system from Corollary~\ref{cor: invariance}, and identify it with Van Diejen's operator~\eqref{eqn: VD-E op}.

\begin{theorem}\label{thm: VD-E op with more params}
    The elements $\widetilde{D}_i$ defined by~\eqref{eqn: D tilde}, \eqref{eqn: almost VD-E} satisfy
    \begin{equation}
    \begin{aligned}\label{eqn: VD-E op with more params}
        \Res (e\widetilde{D}_n e) \propto \Res &\left( \sum_{i=1}^n \widetilde{D}_i \right) \propto 
        \sum_{i=1}^n \Bigg( (b_1+b_2 X_i^{-1} + b_3^2 X_i^{-2}) 
        \left(\prod_{j \neq i}^n \frac{\tau^2 X_i - X_j}{X_i - X_j} \right) t_i  \\
        &\qquad + \left. (b_4+b_5 X_i^{-1} + q b_6^2 X_i^{-2})  
        \left(\prod_{j \neq i}^n \frac{X_i - \tau^2 X_j}{X_i - X_j} \right) t_i^{-1} \right. \\
        &\qquad +  \tau^{n-1} (b_2b_6b_3^{-1} + b_3b_5b_6^{-1}) X_i^{-1} + \tau^{n-1} b_3b_6(1+q)X_i^{-2} 
        \Bigg) \\
        &\qquad + \tau^{n-1} b_3b_6(\tau^2-q)(\tau^{-2}-1) \sum_{i < j}^n X_i^{-1} X_j^{-1}.
    \end{aligned}
    \end{equation}
    Thus, $\mathrm{Res} (e\widetilde{D}_n e)$ is proportional to Van Diejen's Hamiltonian $H$ \eqref{eqn: VD-E op} if $b_1 = 1$,
    \begin{equation}\label{eqn: b_i for VD-E}
         b_2 = -(\tau_0+\tau_3), \quad b_3 = (\tau_0 \tau_3)^{1/2} = -\tau^{n-1} b_6, \quad b_4 = \frac{q \tau^{2(1-n)}\tau_0 \tau_3}{\tau_1\tau_2},  \quad b_5 = - b_4(\tau_1 + \tau_2). 
    \end{equation}
\end{theorem}

The proof proceeds by standard techniques, but we include it for completeness.
\begin{proof}
    From Lemma~\ref{lem: T_k and D tilde}, it follows that $[T_k, \sum_{i=1}^n \widetilde{D}_i] = 0$ for all $k$, hence using the properties of the symmetriser $e$, we get $e \widetilde{D}_n e = (\sum_{j=0}^{n-1} \tau^{2j})^{-1} \sum_{i=1}^n \widetilde{D}_i e$, which shows $\Res (e\widetilde{D}_n e) \propto \Res ( \sum_{i=1}^n \widetilde{D}_i)$. We now compute the latter by considering smaller parts at a time. We use $\fS_n$-invariance (Corollary~\ref{cor: invariance}) and
    formulas~\eqref{eqn: Y_i in terms of pi}--\eqref{eqn: action of T_k inverse}. 
    Let 
    \begin{align*}
        L^+ &= \sum_{i=1}^n T^+_{i,n-1}\left(b_1 + b_2 X_n^{-1} + b_3^2 X_n^{-2}\right)Y_n T^-_{n-1,i}, \\
        L^- &= \sum_{i=1}^n (T^{-1})^-_{i-1,1}\left(b_4 + b_5 X_1^{-1} + q b_6^2 X_1^{-2}\right) Y_1^{-1} T^+_{1,n-1} T^-_{n-1,i}, \\
        L^0 &= \sum_{i=1}^n \left( \left( b_2 b_6 b_3^{-1} + b_3b_5 b_6^{-1} \right) X_i^{-1} + b_3b_6 T^+_{i,n-1}X_n^{-2}T^-_{n-1,i} + qb_3b_6 (T^{-1})^-_{i-1,1}X_1^{-2}(T^{-1})^+_{1,i-1} \right),
    \end{align*}
    so that $\Res ( \sum_{i=1}^n \widetilde{D}_i) = \Res(L^+ + L^- + L^0)$ by Lemma~\ref{lem: alt expr D tilde}.

    Firstly,
    \begin{equation*}
        \Res (L^+) = 
       \Res \left( \sum_{i=1}^n \tau^{1-i}  T^+_{i,n-1}\left(b_1 + b_2 X_n^{-1} + b_3^2 X_n^{-2}\right)t_n\right), 
    \end{equation*}
    from where we see that the term containing $t_1$ can,
    due to formula~\eqref{eqn: action of T_k}, only come from
    \begin{equation*}
        \Res \left( T^+_{1,n-1}\left(b_1 + b_2 X_n^{-1} + b_3^2 X_n^{-2}\right)t_n\right).
    \end{equation*}
    Using~\eqref{eqn: action of T_k}, we compute the coefficient at $t_1$ to be 
    \begin{equation*}
        \tau^{1-n}(b_1+b_2 X_1^{-1} + b_3^2 X_1^{-2}) 
        \left(\prod_{j = 2}^n \frac{\tau^2 X_1 - X_j}{X_1 - X_j} \right).
    \end{equation*}
    We use $\fS_n$-invariance to deduce the coefficient at $t_i$ for other $i$.

    Next, since $\pi = t_1^{-1} s_1 s_2 \cdots s_{n-1}$ using~\eqref{eqn: action of pi}, we have  
    \begin{equation*}
       \Res (L^-)  = 
       \Res \left( \sum_{i=1}^n \tau^{n-i} (T^{-1})^-_{i-1,1} \left( b_4  + b_5 X_1^{-1} + q b_6^2 X_1^{-2} \right) t_1^{-1}  \right), 
    \end{equation*}
    from where we see that the term containing $t_n^{-1}$ can,
    due to formula~\eqref{eqn: action of T_k inverse}, only come from
    \begin{equation*}
       \Res \left( (T^{-1})^-_{n-1,1} \left( b_4  + b_5 X_1^{-1}  + q b_6^2 X_1^{-2} \right) t_1^{-1} \right). 
    \end{equation*}
    Using~\eqref{eqn: action of T_k inverse}, we compute the coefficient at $t_n^{-1}$ to be  
    \begin{equation*}
       \tau^{1-n} ( b_4  + b_5 X_n^{-1}  + q b_6^2 X_n^{-2}) \left(\prod_{j = 1}^{n-1} \frac{X_n - \tau^2 X_j}{X_n - X_j} \right) t_n^{-1}.
    \end{equation*}
    We use $\fS_n$-invariance to deduce the coefficient at $t_i^{-1}$ for other $i$.

    Next, by repeatedly using that $T_k^{-1} = T_k + \tau^{-1} - \tau$ and relations~\eqref{eqn: T_k and X_i}, one has 
    \begin{equation}\label{eqn: Ts past X_n}
        (T^{-1})^+_{i,n-1} X_n^{-1} = X_i^{-1} (T^{-1})^+_{i,n-1} + (\tau^{-1} - \tau) \sum_{j=i+1}^n X_j^{-1} (T^{-1})^+_{i, j-2} (T^{-1})^+_{j,n-1}. 
    \end{equation} 
    Using this, we get 
    \begin{align*}\label{eqn: X_n^{-2}}
       \Res \left( \sum_{i=1}^n T^+_{i,n-1}X_n^{-2}T^-_{n-1,i} \right) 
       &= \sum_{i=1}^n X_i^{-2} + \tau^2(\tau^{-2} - 1) \sum_{i < j}^n  X_i^{-1}X_j^{-1}; 
    \end{align*}
    similarly, 
    \begin{equation}\label{eqn: Ts past X_1}
        T^-_{i-1, 1}X_1^{-1} = X_i^{-1}T^-_{i-1, 1} + (\tau - \tau^{-1}) \sum_{j=1}^{i-1} X_j^{-1} T^-_{i-1, j+1} T^-_{j-1,1}, 
    \end{equation}
    hence
    \begin{equation*}
        \Res \left( \sum_{i=1}^n(T^{-1})^-_{i-1,1}X_1^{-2}(T^{-1})^+_{1,i-1} \right) = 
        \sum_{i=1}^n X_i^{-2} - (\tau^{-2} - 1) \sum_{i<j}^n X_i^{-1} X_j^{-1},
    \end{equation*}
    and it follows that $\Res(L^0)$ has the required form. 
\end{proof}

\begin{remark}\label{rem: special case of VD}
    The operator~\eqref{eqn: VD-E op with more params}, as written, has two more parameters than the operator~\eqref{eqn: VD-E op}, but they are not essential; the extra parameters just have to do with an overall scaling freedom for the Hamiltonian and the gauging freedom that allows to replace $t_i^{\pm 1}$ by $\eta^{\pm 1} t_i^{\pm 1}$ for any $\eta \in \C^\times$. A similar situation occurs in~\cite[Remark~6.10]{Feigin_2023}, where a degenerate case of Van Diejen's operator was considered.
    
    For example, making the gauge transformation of~\eqref{eqn: VD-E op with more params} corresponding to $\eta = - \tau^{n-1}b_6b_3^{-1}$, scaling the resulting operator by $\eta^{-1}$, and replacing $b_4$, $b_5$ by $b_4' \coloneqq b_4 b_3^2 b_6^{-2}$ and $b_5' \coloneqq b_5 b_3^2 b_6^{-2}$ allows to remove the dependence on $b_6$ from the Hamiltonian. \hfill \qedsymbol
\end{remark}

Appendix~\ref{app: centraliser}, written by L.\ Rybnikov, relates the algebra of quantum integrals for the operator~\eqref{eqn: VD-E op} coming from Corollary~\ref{cor: invariance} with the integrals obtained by Van Diejen in~\cite{vD}.


Taking combinations of $\theta$ and $\theta'$ associated with more general polynomials than in \eqref{eqn: almost VD-E} such that the compositions are still well-defined produces generalisations of the Hamiltonian~\eqref{eqn: VD-E op}. For example, the following statement is immediate.
\begin{theorem}\label{thm: B_i}
   For any $f \in \C[z,z^{-1}]$, the elements $B_i$ given by
    \begin{equation*}
        B_i = \theta_f(E_i),
    \end{equation*}
    where $E_i$ is defined by~\eqref{eqn: E_i}, satisfy that $\{e B_n^m e\}_{m \in \Z_{\geq 1}}$ pairwise commute, and $\{\Res(e B_n^m e)\}_{m \in \Z_{\geq 1}}$ is a set of commuting $\fS_n$-invariant difference operators.
\end{theorem}
\begin{proof}
    It follows from the proof of Proposition~\ref{prop: D tilde commutators} that $B_i$ satisfy the same commutation relations as  $\widetilde{D}_i$, and also the same relations with the elements~$T_k$. Hence, by the same reasons as for Theorem~\ref{thm: commutativity for VD-E}, the elements $\{e B_n^m e\}_{m \in \Z_{\geq 1}}$ pairwise commute, as required.
\end{proof}
Let us illustrate this theorem with a concrete example. 

\begin{example}\label{ex: generalised VD-E}
    One of the simplest ways to generalise the elements $\widetilde{D}_i$ from above is to consider the elements $B_i$ given by
    \begin{equation*}
        B_i = \theta_{a_7 + a_8 z^{-1} + a_9 z^{-2} + a_{10} z}(E_i).
    \end{equation*}
   The Hamiltonian $\Res(eB_ne)$ is a simultaneous generalisation of the operator~\eqref{eqn: VD-E op with more params}, since 
   \begin{equation*}
       B_i |_{a_9 = a_{10} = 0} = \widetilde{D}_i,
   \end{equation*}
   and of the operator from~\cite[Proposition 6.11]{Feigin_2023} (which can be thought of as a cyclotomic MR operator) with $l_1=l_2=2$ and generic parameters, since 
   \begin{align*}
       B_i|_{\substack{a_1 = a_6 = b_4 = 0, \\ a_2 = a_3 = a_5 =1}} 
       &= \theta_{\a_2 z^2 + \a_1 z + \a_0 + \a_{-1}z^{-1} + \a_{-2} z^{-2}}(X_i^{-1}),
   \end{align*} 
   for
   \begin{equation*}
       \a_2 = a_{10}, \quad \a_1 = a_7 + a_4 a_{10}, \quad \a_0 = a_4a_7+a_8, \quad \a_{-1} = a_9 + a_4a_8,\quad \a_{-2} = a_4a_9,
   \end{equation*}
   which is of the same form as the element $\cD_i^{(2,2)}$ from~\cite[(6.1)]{Feigin_2023}.
   Here we used that
   \begin{equation*}
       \theta'_1 = \id, \qquad \theta_f \circ \theta_g = \theta_{fg}, \qquad (\theta_{f} \circ \theta'_{z^{-1}})(Y_i) = \theta_{zf}(X_i^{-1}). 
   \end{equation*}
   In particular, this Hamiltonian is thus a generalisation of Chalykh--Fairon operator~\cite[(5.18)]{ChalykhFairon}, which is obtained when we further specialise to $\a_{-1} = \a_{-2} = 0$ by putting $a_4 = a_9 = 0$. 

   The operator $\Res(eB_ne)$ has highest and lowest terms proportional respectively to 
   \begin{align*}
       \sum_{i=1}^n \frac{1}{X_i^2} \left( \prod_{k=0}^{2}  \prod_{j \neq i}^n \frac{q^k \tau^2 X_i - X_j}{q^k X_i - X_j} \right) t_i^3 \quad \textnormal{and} \quad \sum_{i=1}^n \frac{1}{X_i^2} \left( \prod_{k=0}^{2} \prod_{j \neq i}^n \frac{ X_i - q^k \tau^2 X_j}{X_i - q^k X_j} \right)t_i^{-3}. 
   \end{align*}
   In Appendix~\ref{app: generalisation of VD-E}, we give an explicit formula for the Hamiltonian $\Res(eB_ne)$ for $n=2$, for concreteness.
\end{example}

\subsection{Other external potentials}\label{sec: other external potentials}

\subsubsection{Special case of another Van Diejen's operator and related systems}

In~\cite{vD}, Van Diejen also obtained another difference Hamiltonian with a more general external potential than in the operator~\eqref{eqn: VD-E op}, along with one quantum integral for it.
The Hamiltonian is given by formula~\cite[(3.38)]{vD}.
He derived it 
by taking a limit of his elliptic generalisation of Koornwinder's operator (in other words, $q$-difference generalisation of Inozemtsev's elliptic CM system of type $BC_n$) that he introduced in~\cite{vD2} and for which he constructed in \textit{loc.~cit.}~one quantum integral. The proof of quantum integrability
of the elliptic Koornwinder operator was completed by Komori and Hikami in~\cite{KomoriHikami1, KomoriHikami2}, who provided explicit formulas for a complete set of commuting quantum integrals. This would lead via the above limit to further quantum integrals for~\cite[(3.38)]{vD}, 
however, as we are looking here for an algebraic framework behind 
the integrability, instead of taking this route, we realise below in this section a special case of this Hamiltonian by providing an analogue of Cherednik operators for it.

After a gauge transformation, and making change to exponential variables, 
the Hamiltonian~\cite[(3.38)]{vD} is 
equivalent to
    \begin{align}
        &  \label{eqn: more general VD op} \\
        &\sum_{i=1}^n \Bigg( (X_i-\tau_0) (X_i-\tau_1 ) (1-\tau_2 X_i^{-1}) (1-\tau_3 X_i^{-1})
        \left(\prod_{j \neq i}^n \frac{\tau^2 X_i - X_j}{X_i - X_j} \right) t_i \nonumber \\
        &\quad + \left. q^{-1} (X_i-\tau'_0) (X_i-\tau'_1 ) (1-\tau'_2 X_i^{-1}) (1-\tau'_3 X_i^{-1}) 
        \left(\prod_{j \neq i}^n \frac{\tau^{-2} X_i - X_j}{X_i - X_j} \right) t_i^{-1} \right. \nonumber \\
        &\quad - (1+q^{-1})X_i^2  +  \sum_{r=0}^3 ( \tau_r+ q^{-1} \tau'_r) X_i 
         + \sum_{0\leq r<s<t \leq 3}(\tau_r \tau_s \tau_t + q^{-1} \tau'_r \tau'_s \tau'_t) X_i^{-1} \nonumber \\ 
        &\quad - (1+q)\tau_0 \tau_1\tau_2\tau_3X_i^{-2} \Bigg)  - (\tau^2-q)(\tau^{-2}-1)\sum_{i < j}^n \Bigg( q^{-1}X_iX_j + \tau_0 \tau_1\tau_2\tau_3 X_i^{-1} X_j^{-1} \Bigg), \nonumber
    \end{align}
where $\tau_r, \tau'_r \in \C$ ($r=0,1,2,3$) are coupling constants satisfying the constraint
\begin{equation}\label{eqn: condition on params}
    \tau'_0 \tau'_1\tau'_2\tau'_3 = q^2\tau_0 \tau_1\tau_2\tau_3.
\end{equation}

The limiting case of the operator~\eqref{eqn: more general VD op} that corresponds to an operator of the type~\eqref{eqn: VD-E op} is obtained by putting $\tau_0 = \tau_0'$ and $\tau_1 = q^{-2} \tau_1'\tau_2'\tau'_3 \tau_2^{-1}\tau_3^{-1}$, multiplying~\eqref{eqn: more general VD op} by $\tau_0^{-1}\tau_1^{-1}$ and taking the limit $\tau_0, \tau_1 \to \infty$ while keeping $\tau_2, \tau_3, \tau_2', \tau_3'$ fixed (in particular, $\tau_0', \tau_1' \to \infty$). 

In a $q \to 1$ differential limit, the Hamiltonian~\eqref{eqn: more general VD op} reduces to the trigonometric CM operator with an external potential of the form~\cite{vD}
\begin{equation*}
    \sum_{i=1}^n\left(\a_1 X_i^2 + \a_2 X_i + \a_3 X_i^{-1} + \a_4 X_i^{-2}\right)    \qquad (\alpha_i \in \C),
\end{equation*}
which was introduced, at the classical level, by Inozemtsev in \cite{Inozemtsev}. Its rational degeneration is the rational CM system with a quartic external potential.

It turns out that the endomorphisms $\theta_f$, $\theta'_f$ from Section~\ref{sec: endos} can be used to obtain an analogue of Cherednik operators also for another special case of the operator~\eqref{eqn: more general VD op} different than~\eqref{eqn: VD-E op}. Indeed, let us define 
\begin{equation} 
\begin{aligned}\label{eqn: D for more general VD}
  A_n &= \left(\theta'_{a_1 z^3 + a_2 z^2 + a_3z + a_4 + a_5 z^{-1}} \circ \theta_{1 + a_6 z^{-1}} \circ\theta'_{z^{-1}} \right)(Y_n) + a_7 X_n \cT^{-1}   \\  
  &= \left(a_1 X_n^2 + a_2 X_n + a_3 + a_4 X_n^{-1} + a_5 X_n^{-2} \right)Y_n + a_6 X_n^{-1} + a_7 X_n \cT^{-1}.  
\end{aligned}
\end{equation}
Then we have the following theorem.

\begin{theorem}\label{thm: more general VD}
    The elements $\{e A_n^m e\}_{m \in \Z_{\geq 1}}$ pairwise commute, and  $\{\Res(e A_n^m e) \}_{m \in \Z_{\geq 1}}$ is a set of commuting $\fS_n$-invariant difference operators, with $\Res (eA_n e)$ proportional to
    \begin{align*}  
        \sum_{i=1}^n \Bigg( (a_1 X_i^2 + a_2 X_i + a_3 + a_4 X_i^{-1} + a_5 X_i^{-2}) 
        \left(\prod_{j \neq i}^n \frac{\tau^2 X_i - X_j}{X_i - X_j} \right) t_i + \tau^{n-1}a_6 X_i^{-1} + \tau^{n-1}a_7 X_i 
        \Bigg). \\
    \end{align*}
\end{theorem}
\begin{proof}
    Let $A_i = T_{i, n-1}^+ A_n T_{n-1, i}^-$. Recall that for any $f$, we have
    $\theta'_{f(z)} = \varphi\circ \theta_{f(z^{-1})} \circ \varphi$, where $\varphi$ is the anti-involution~\eqref{eqn: FT}, and that $(\theta_{z^{-1}f} \circ\theta'_{z^{-1}})(Y_i) = \theta_f(X_i^{-1})$ and $X_i^{-1} = \varphi(Y_i)$. Thus, we have $A_i = \varphi(A_i')$ for 
    \begin{align*}
        A_i' 
            &= \theta_{a_1 z^{-3} + a_2 z^{-2} + a_3 z^{-1} + a_4 + a_5 z} \left( \theta'_{a_6 + z^{-1}}(Y_i)  + a_7 Z_i \right),
    \end{align*} 
    where $Z_i$ is defined in~\eqref{eqn: D tilde}. Note that $\theta'_{a_6 + z^{-1}}(Y_i)  + a_7 Z_i$ is of the same form as a special case of the elements $E_i$ defined in~\eqref{eqn: E_i}, whose commutator $[E_i, E_j]$  was computed in the proof of Proposition~\ref{prop: D tilde commutators}. We deduce that $[A_i', A_j']$ ($i < j$) equals the right-hand side of~\eqref{eqn: D tilde commutators} with $b_1b_4$ replaced by $a_6a_7$, and that $A_i'$ have the same relations with the elements~$T_k$ as $\widetilde{D}_i$ do (given in Lemma~\ref{lem: T_k and D tilde}). Hence, by the same reasons as for Theorem~\ref{thm: commutativity for VD-E}, the elements $\{e (A_n')^m e\}_{m \in \Z_{\geq 1}}$ pairwise commute. It follows that $\{e A_n^m e\}_{m \in \Z_{\geq 1}}$ pairwise commute and applying $\Res(\cdot)$ gives a set of commuting $\fS_n$-invariant difference operators.
    The Hamiltonian $\Res(eA_ne)$ can be computed using similar methods as in the proof of Theorem~\ref{thm: VD-E op with more params}. 
\end{proof}

    The Hamiltonian from Theorem~\ref{thm: more general VD} corresponds to the limit of the operator~\eqref{eqn: more general VD op} obtained by putting $\tau_2' = (\tau_1')^{-1}$ (the condition~\eqref{eqn: condition on params} then becomes $\tau'_0 \tau'_3 = q^2\tau_0 \tau_1\tau_2\tau_3$), scaling the operator~\eqref{eqn: more general VD op} by $(\tau_1')^{-1}$, performing a gauge transformation such that $t_i^{\pm 1} \mapsto (\tau_1')^{\pm 1} t_i^{\pm 1}$, and letting $\tau_1' \to \infty$, which gives
    \begin{align*}
        \sum_{i=1}^n \Bigg( (X_i-\tau_0) (X_i-\tau_1 ) (1-\tau_2 X_i^{-1}) (1-\tau_3 X_i^{-1})
        \left(\prod_{j \neq i}^n \frac{\tau^2 X_i - X_j}{X_i - X_j} \right) t_i + q \tau_0 \tau_1 \tau_2 \tau_3X_i^{-1} + q^{-1}X_i \Bigg). 
    \end{align*}

From the proof of Theorem~\ref{thm: more general VD}, it is immediate that the operator in that theorem is a particular case of a more general situation when instead of the element $A_n$~\eqref{eqn: D for more general VD} one takes $A_n = \varphi(B_n) = \varphi(\theta_f(E_n))$ for any $f \in \C[z,z^{-1}]$, where $B_n$ are the elements from Theorem~\ref{thm: B_i}. The resulting systems are Fourier transforms of the systems from Theorem~\ref{thm: B_i}.
Let us give a concrete example of such a generalisation.

\begin{example}
    Let us consider the case $A_n = \varphi(\widetilde{D}_n)$ for the elements $\widetilde{D}_n$ defined by~\eqref{eqn: almost VD-E}--\eqref{eqn: D tilde}, which, recall, are the example of $B_n = \theta_f(E_n)$ for $f$ of degree at most $1$ in $z^{-1}$. In that case, one can compute that $\Res (eA_n e)$ is proportional to
    
    \begin{align*}
        &\sum_{i=1}^n (b_3 + qb_6 X_i)(b_6+b_3X_i^{-1})\left( \prod_{j \neq i}^n \frac{(\tau^2 X_i - X_j)(q \tau^2 X_i - X_j)}{(X_i - X_j)(q X_i - X_j)} \right) t_i^2 \\
        &+ \sum_{i < j}^n \frac{q(\tau^2-1)(\tau^2-q)(b_3 + b_6X_i)(b_3 + b_6X_j)(X_i + X_j)}{(qX_i - X_j)(qX_j - X_i)} 
         \left(\prod_{l \neq i,j}^n \frac{(\tau^2 X_i - X_l)(\tau^2 X_j - X_l)}{(X_i- X_l)(X_j- X_l)} \right) t_i t_j \\
        &+ \tau^{n-1} b_3^{-1}b_6^{-1} \sum_{i=1}^n (b_3 + b_6 X_i)(b_3b_5+b_2b_6X_i^{-1})\left( \prod_{j \neq i}^n \frac{\tau^2 X_i - X_j}{X_i - X_j} \right) t_i
        + \tau^{2(n-1)}\sum_{i=1}^n \left( b_1 X_i^{-1} + b_4 X_i \right). 
    \end{align*}
    The computation is similar to that in Theorem~\ref{thm: VD-E op with more params} (cf.\ also Appendix~\ref{app: higher powers}), so we omit it.
    One interpretation of this operator is that it is a generalisation to more general external terms of the Chalykh--Fairon operator~\cite[(5.18)]{ChalykhFairon}, to which it reduces in the limit when we put $b_1 = \beta \tau^{2(1-n)}$, $b_2 = b_6$, $b_3 = q^{-1/2}$, $b_4=0$, and $b_5 = \alpha\tau^{1-n}q^{1/2}b_6$, and let $b_6 \to 0$. \newline
\end{example}

\subsubsection{Higher powers of $X$}
The Hamiltonian~\eqref{eqn: VD-E op} contained external potential terms that were linear or quadratic in the variables $\{X_i^{-1}\}$.
By considering other combinations of $\theta$ and~$\theta'$, it is possible to obtain also external terms with higher degrees in these variables.

To illustrate this, let us consider, for example, 
\begin{equation}
\begin{aligned}\label{eqn: D for higher powers}
    D_i &= \left(\theta_{b+az^{-1}} \circ \theta'_{z^{-1}} \circ \theta_{z} \circ \theta'_{z^{-1}}\right)(Y_i) \\
    &= T_{i,n-1}^+ \left( X_n^{-1}(b+aY_n^{-1}) \right)^2Y_n X_n^{-1}(bY_n + a) T_{n-1,i}^- \qquad (a, b \in \C).
\end{aligned}
\end{equation}
We then obtain the integrable Hamiltonian $\Res\left(\sum_{i=1}^n D_i\right)$ equal,  
as proved in Appendix~\ref{app: higher powers},~to
\begin{align}
    & \label{eqn: higher powers} \\
    &q^{-1}\tau^{2(1-n)} b^3  \sum_{i=1}^n \frac{1}{X_i^3} \left( \prod_{j \neq i}^n \frac{(\tau^2 X_i - X_j)(q \tau^2 X_i - X_j)}{(X_i - X_j)(q X_i - X_j)} \right) t_i^2 \nonumber \\
    &+ q\tau^{2(1-n)} b^3 \sum_{i < j}^n \frac{(\tau^2-1)(\tau^2-q)(X_i + X_j)}{X_iX_j(qX_i - X_j)(qX_j - X_i)} 
         \left(\prod_{l \neq i,j}^n \frac{(\tau^2 X_i - X_l)(\tau^2 X_j - X_l)}{(X_i- X_l)(X_j- X_l)} \right) t_i t_j \nonumber \\
    &+  \tau^{1-n} a b^2 \sum_{i=1}^n \left(\prod_{j \neq i}^n \frac{\tau^2 X_i -  X_j}{X_i - X_j}\right)\left( \frac{(1+q+q^{-1})}{X_i^3} + \sum_{j \neq i}^n \frac{(\tau^2-q)(\tau^{-2}-1)}{X_i^2X_j} \right)t_i \nonumber \\ 
    &+ q^2 a^3 \tau^{1-n} \sum_{i=1}^n \frac{1}{X_i^3} \left( \prod_{j \neq i}^n \frac{ X_i - \tau^2 X_j}{X_i -  X_j} \right)t_i^{-1} \nonumber \\
    &+ a^2 b \left( \sum_{i=1}^n \frac{(1+q+q^2)}{X_i^3} + \sum_{\substack{i,j=1 \\ i \neq j}}^n \frac{(1+q)(\tau^2 - q)(\tau^{-2}-1)}{X_i^2X_j} + \sum_{i < j < k}^n \frac{(\tau^2-q)^2(\tau^{-2}-1)^2}{X_iX_jX_k} \right). \nonumber \\ \ \nonumber
\end{align}
Compare its coefficents with those of the Hamiltonian from~\cite[pp.~37--38]{Feigin_2023} (and also Chalykh--Fairon operator~\cite[(5.18)]{ChalykhFairon}), which contains the same types of shifts (that is, $t_i^2$, $t_it_j$, $t_i^{\pm 1}$, and the trivial shift) as the operator~\eqref{eqn: higher powers}.

If we instead considered
$$D_i = \left(\theta_{a+bz^{-1}} \theta'_{z^{-3}}\right)(Y_i) = T_{i,n-1}^+ \left( X_n^{-1}(a+bY_n^{-1}) \right)^3Y_n T_{n-1,i}^-,$$
then $\Res\left(\sum_{i=1}^n D_i\right)$ would be (up to a multiplicative constant) the operator~\eqref{eqn: higher powers} with $q$, $\tau$ changed to $q^{-1}$, $\tau^{-1}$ (and, therefore, the $q$-shift operator $t_i$ changed to $t_i^{-1}$). 

    Connecting this to our discussion in Section~\ref{sec: gen vD}, it is clear that there exists a joint generalisation of the operator~\eqref{eqn: higher powers} and the operator~\eqref{eqn: VD-E op with more params} with $b_4 = 0$, obtained by taking
    \begin{equation*}
        D_i =  \left(\theta_{a_8 + a_9 z^{-1}} \circ \theta'_{a_6 + a_7 z^{-1}} \circ \theta_{a_3 + a_4 z^{-1} + a_5 z} \circ\theta'_{a_1 + a_2 z^{-1}} \right)(Y_i),
    \end{equation*}
    which combines linear, quadratic, and cubic external terms, and has the same types of shifts as the operator~\eqref{eqn: higher powers}.

\begin{remark}
    For all of the above systems that we obtained in Sections~\ref{sec: gen vD} and~\ref{sec: other external potentials}, there should exist integrable generalisations to the case of two different types of particles obtainable by adapting a procedure from~\cite{FS} that uses quotients of the polynomial representation of DAHA at special values of the parameters --- this is one of the benefits of having a realisation of the above integrable systems through the DAHA.
    In the case of Van Diejen's system~\eqref{eqn: VD-E op}, we gave such a generalisation in~\cite{Feigin_2023} by a different method.
    In addition, having an analogue of Cherednik operators for these systems should allow (at least in the case when they commute) to obtain their generalisations to the case of particles with spin internal degrees of freedom, using induced modules of the DAHA (see \cite{Lamers} and references therein).  
\end{remark}

\section{Differential case}\label{sec: differential case}

Van Diejen's Hamiltonian~\eqref{eqn: VD-E op} reduces in a $q \to 1$ limit to the CM operator with Morse potential, as shown by Van Diejen~\cite{vD}. In terms of the operator~\eqref{eqn: VD-E op with more params}, such a limit can be performed as follows. Let $b_1 = b_4 = 1$, $b_3 = b_6 = h \sqrt{\beta}/2$, and $b_2 = b_5 = \alpha h^2/4$, and let $\tau = q^{-c/2}$ and $q = e^h$ (so that $q \to 1$ corresponds to $h \to 0$) with $\alpha, \beta, c \in \C$. Make also the change of variables $X_i = e^{-x_i}$. Then 
the expansion of~\eqref{eqn: VD-E op with more params} around $h=0$ is 
\begin{equation*}
    2n - h c n(n-1) + h^2 \left( \Delta - \sum_{i<j}^n c \coth\left(\frac{x_i - x_j}{2}\right)(\partial_{x_i} - \partial_{x_j}) + \sum_{i=1}^n\left(\alpha e^{x_i} + \beta e^{2x_i} \right) + \mathrm{const} \right), 
\end{equation*}
where $\Delta = \sum_{i=1}^n \partial_{x_i}^2$ is the Laplacian. The term at $h^2$ is,  up to the additive constant, the CM operator with Morse potential in radial gauge.

Applying a similar limit to the element $\widetilde{D}_n$ defined by \eqref{eqn: D tilde}, \eqref{eqn: almost VD-E} leads to an ansatz for an analogue of trigonometric Dunkl operators, which we denote below by $d_i$, for the CM system with Morse potential. 

Let $b_1 = b_4 = 1$, $b_3 = b_6 = h \sqrt{\beta}/2$, and $b_2 = b_5 = \alpha h^2/4$, so that 
\begin{align*}
   \widetilde{D}_n &=  \left(1 + \tfrac{\alpha h^2}{4} X_n^{-1} + \tfrac{\beta h^2}{4} X_n^{-2}\right)Y_n + \left(\cT^{-1} + \tfrac{\alpha h^2}{4} X_n^{-1} + \tfrac{q \beta h^2}{4} X_n^{-1}\cT X_n^{-1}\right) Y_n^{-1} \\
  &\qquad \quad + \tfrac{\alpha h^2}{2} X_n^{-1} + \tfrac{\beta h^2}{4} X_n^{-1}(1+q\cT)X_n^{-1}.
\end{align*}
Making the assignments~\eqref{eqn: trigonometric degeneration}, imposing the relations of the DAHA, and expanding around $h=0$, we get
\begin{equation*}
    \widetilde{D}_n = 2 + h c \omega_n + h^2 \left(y_n^2 - c \omega_n y_n + \alpha X_n^{-1} + \beta X_n^{-2} + \eta  \right) + O(h^3),
\end{equation*}
where 
we defined
\begin{equation*}
    \omega_n = \sum_{i=1}^{n-1} s_{n-1} \cdots s_{i+1} s_i s_{i+1} \cdots s_{n-1},
\end{equation*}
and $\eta$ is some expression that involves only the generators $\{s_k\}$. As an element of the group algebra of the symmetric group,
$
    \omega_n = \sum_{i=1}^{n-1} s_{in}.
$

The above expansion of $\widetilde{D}_n$ suggests to take the following definition of $d_n$:
\begin{equation*}
    d_n = y_n^2 - c \omega_n y_n + \alpha X_n^{-1} + \beta X_n^{-2}.
\end{equation*}
It is convenient to choose $d_i$ ($i=1, \dots, n$) to be equivariant and to express them in terms of the equivariant Polychronakos' Dunkl operators $\pi_i \coloneqq X_i y_i^{\rat}$ \cite{Polychronakos, ChalykhSurvey}, where $y_i^{\rat}$ is defined through~\eqref{eqn: Cherednik's Dunkls} above. These are related to the element $y_n$ as follows (compare with the case of Heckman's Dunkl operators from Remark~\ref{rem: Heckman}): 
\begin{equation*}
    \pi_i = s_{in}y_n s_{in} 
\end{equation*}  
(note $y_n = \pi_n$). The elements $\pi_i$ satisfy
\begin{equation} \label{eqn: pi relations}
\begin{aligned}
     &w \pi_i = \pi_{w(i)} w, \qquad \qquad \qquad (w \in \fS_n)\\
     &[\pi_i, \pi_j] = c s_{ij} (\pi_j - \pi_i). 
\end{aligned}
\end{equation}

Thus, for $i=1, \dots, n$, we define
\begin{equation}\label{eqn: d_i}
    d_i =  s_{in} d_n s_{in} = \pi_i^2 - c \omega_i \pi_i + \alpha X_i^{-1} + \beta X_i^{-2},
\end{equation}
where
\begin{equation*}
    \omega_i \coloneqq s_{in} \omega_n s_{in} = \sum_{j \neq i}^n s_{ij}.
\end{equation*}  

\begin{lemma}\label{lem: equivariance}
    The elements $d_i$ \eqref{eqn: d_i} are equivariant, $w d_i = d_{w(i)}w$ for all $w \in \fS_n$.
\end{lemma}
\begin{proof}
    This follows from equivariance of $\pi_i$, $X_i$, and $\omega_i$. 
\end{proof}

\begin{theorem}\label{thm: d commutators}
    The elements $d_i$~\eqref{eqn: d_i} satisfy the following commutation relations
    \begin{equation}\label{eqn: d commutators}
       [d_i, d_j] = c^2 s_{ij} \sum_{k \neq i,j}(s_{kj}d_i - s_{ki}d_j)
    \end{equation}
    for all $i,j \in \{1, \dots, n\}$.
\end{theorem}
\begin{proof}
    We will first show that 
    \begin{equation}\label{eqn: d commutators for n, n-1}
        [d_{n-1}, d_n] = c^2 s_{n-1} \sum_{i \neq n, n-1}(s_{in}d_{n-1} - s_{i,n-1}d_n).
    \end{equation}
    Then for any $1 \leq i < j \leq n$, using Lemma~\ref{lem: equivariance}, we will get
    \begin{align*}
        [d_i, d_j] &= s_{jn} s_{i,n-1} [d_{n-1},d_n] s_{i,n-1} s_{jn} = c^2 s_{jn} s_{in} \sum_{k \neq i,n} (s_{kn}d_i - s_{ki}d_n) s_{jn} = c^2 s_{ij} \sum_{k \neq i,j}(s_{kj}d_i - s_{ki}d_j),
    \end{align*}
    as required.

    Let 
    \begin{equation}\label{eqn: d_i 0}
        d_i^{(0)} = d_i|_{\alpha = \beta = 0}= \pi_i^2 - c \omega_i \pi_i.
    \end{equation}
   We have (see, e.g., \cite[Appendix A]{DunklGorin})
   \begin{align*}
       &[\pi_{n-1}^2, \pi_n^2] = c s_{n-1} (\pi_n^3 + \pi_{n-1}\pi_n^2 - \pi_{n-1}^2 \pi_n - \pi_{n-1}^3), \\
       &[\pi_{n-1}, \pi_n^2] = [\pi_{n-1}^2, \pi_n]= c s_{n-1} (\pi_n^2 - \pi_{n-1}^2), 
   \end{align*}
   which together with relations~\eqref{eqn: pi relations} and the symmetric group algebra identities
   \begin{align*}
       \sum_{i \neq n} s_{in} \sum_{j \neq n, n-1} s_{j, n-1} &= \sum_{i \neq n-1} s_{i,n-1} \sum_{j \neq n, n-1} s_{jn}
   \end{align*}
   and
   \begin{align*}
       \sum_{i \neq n} s_{in} \sum_{j \neq n, n-1} s_{j, n-1} s_{n-1} &= s_{n-1} \sum_{j \neq n, n-1} s_{j,n-1} \sum_{i \neq n} s_{in} \\
       &= s_{n-1}\sum_{j \neq n, n-1} s_{j n}  \sum_{i \neq n-1} s_{i,n-1}
   \end{align*}
   can be used to straightforwardly compute that 
   \begin{equation}\label{eqn: d 0 commutator for n, n-1}
       [d_{n-1}^{(0)}, d_n^{(0)}] = c^2 s_{n-1} \sum_{i \neq n, n-1}\left(s_{in}d_{n-1}^{(0)} - s_{i,n-1}d_n^{(0)}\right).
   \end{equation}

    Recall that $\pi_i = X_i y_i^{\rat}$, by definition. The rational Dunkl operators~\cite{Dunkl} satisfy the relations 
   \begin{equation*}
       [y_i^{\rat}, X_j] = \begin{cases}
        1 - c \sum_{l \neq i} s_{il} \textnormal{ if } i = j,\\
        c s_{ij} \textnormal{ if } i \neq j. 
       \end{cases}
   \end{equation*}
   One can use this to show that
   \begin{align*}
       &[X_{n-1}^{-1}, \pi_n] = c s_{n-1}X_n^{-1}, \\
       &[X_{n-1}^{-1}, \pi_n^2] = c s_{n-1}X_n^{-1}(\pi_{n-1} + \pi_n) - c^2 X_{n-1}^{-1}, \\
       &[X_{n-1}^{-2}, \pi_n] = c s_{n-1}(X_n^{-2} + X_{n-1}^{-1}X_n^{-1}), \\
       &[X_{n-1}^{-2}, \pi_n^2] = c s_{n-1}(X_n^{-2} + X_{n-1}^{-1}X_n^{-1})(\pi_{n-1} + \pi_n) - c^2 (X_{n-1}^{-2} + X_{n-1}^{-1}X_n^{-1}) \\ 
       &\qquad \qquad \qquad + c^2 s_{n-1} \sum_{i \neq n, n-1} s_{i, n-1} X_{n-1}^{-1}X_n^{-1},
   \end{align*}
   and relations between $X_n^{-1}$ and $\pi_{n-1}$ are obtained by conjugating the above by $s_{n-1}$. This gives in a straightforward way that
   \begin{equation}\label{eqn: X part}
       [X_{n-1}^{-\delta}, d_n^{(0)}] + [d_{n-1}^{(0)}, X_n^{-\delta}] = c^2 s_{n-1} \sum_{i \neq n, n-1} \left( s_{in} X_{n-1}^{-\delta} - s_{i, n-1} X_n^{-\delta} \right)
   \end{equation}
   for both $\delta = 1,2$. Combining equalities~\eqref{eqn: d 0 commutator for n, n-1} and~\eqref{eqn: X part} gives~\eqref{eqn: d commutators for n, n-1}, completing the proof.
\end{proof}

Recall the idempotent symmetriser 
$e_0 = \frac{1}{n!} \sum_{w \in \fS_n}w$ 
of the group algebra of the symmetric group. 
For a \textit{differential}-reflection operator $\sD$ on $\C[X_1^{\pm 1}, \dots, X_n^{\pm 1}]$, the operator $\Res(\sD)$ is defined similarly to the definition in Section~\ref{sec: commutative subalgs} by moving all the reflections to the right end of every term and then removing them.

\begin{theorem}
    With definition~\eqref{eqn: d_i}, the elements $\{e_0 d_n^m e_0\}_{m \in \Z_{\geq 1}}$ pairwise commute, where $e_0 d_n^m e_0 \propto \sum_{i=1}^n d_i^m e_0$.
    It follows that $\{ \Res(\sum_{i=1}^n d_i^m) \}_{m \in \Z_{\geq 1}}$ is a family of commuting differential operators. Putting $X_i = e^{-x_i}$, we have 
    \begin{equation*}
        \Res\left( \sum_{i=1}^n d_i\right) = \Delta - \sum_{i<j}^n c \coth\left(\frac{x_i - x_j}{2}\right)(\partial_{x_i} - \partial_{x_j}) + \sum_{i=1}^n\left(\alpha e^{x_i} + \beta e^{2x_i} \right) + c(n-1)\sum_{i=1}^n \partial_{x_i},
    \end{equation*}
    which is gauge-equivalent to the CM operator with Morse potential.
\end{theorem}
\begin{proof}
    As in the difference case (Theorem~\ref{thm: commutativity for VD-E}), to prove commutativity, we use that the relations satisfied by $d_i$, $s_k$ given by Theorem~\ref{thm: d commutators}, Lemma~\ref{lem: equivariance} are independent of $\alpha, \beta$, and that in the case $\alpha = \beta = 0$, the elements $\{e_0 d_n^m e_0\}$ trivially commute, since they belong to the commutative spherical subalgebra of a degenerate AHA (the degenerate AHA in question being the algebra generated by all the operators $s_k$ and $\pi_i$).

    Consider the subalgebra $A_0$ of the degenerate AHA generated by all $s_k$ and $d_i^{(0)}$ \eqref{eqn: d_i 0}. The relations obtained by applying Theorem~\ref{thm: d commutators} and Lemma~\ref{lem: equivariance} to $d_i^{(0)}$ enable one to show that~$A_0$ is the linear span of monomials of the form 
    \begin{equation}\label{eqn: basis of A}
        w (d_1^{(0)})^{m_1} \cdots (d_n^{(0)})^{m_n} \qquad \qquad  (w \in \fS_n, \ m_i \in \Z_{\geq 0}).
    \end{equation}
    The degenerate AHA has a PBW basis of monomials 
    $
        w \pi_1^{m_1} \cdots \pi_n^{m_n}. 
    $
    Expanding \eqref{eqn: basis of A} in this basis, we get   
    \begin{equation*}
        w (d_1^{(0)})^{m_1} \cdots (d_n^{(0)})^{m_n} = w \pi_1^{2m_1} \cdots \pi_n^{2m_n} + \ldots,
    \end{equation*}
    where $\ldots$ denotes a linear combination of terms $w' \pi_1^{m_1'} \cdots \pi_n^{m_n'}$ with $\sum_{i=1}^n m_i' < 2\sum_{i=1}^n m_i$.
    Hence the monomials \eqref{eqn: basis of A} are linearly independent and give a PBW-type basis.
    It follows that the algebra $A_0$ admits a presentation with generators $s_k$, $d_i^{(0)}$, with relations obtained from Theorem~\ref{thm: d commutators} and Lemma~\ref{lem: equivariance} applied to $d_i^{(0)}$, and Coxeter relations among $s_k$.  By Theorem~\ref{thm: d commutators} and Lemma~\ref{lem: equivariance}, we can thus define an algebra homomorphism $\phi: A_0 \to \bH_n^{\trig}$ by $s_k \mapsto s_k$, $d_i^{(0)} \mapsto d_i$, and the commutativity of 
    $\{e_0 d_n^m e_0\}$ follows.

    To compute the Hamiltonian, we use the equivariance of $\pi_i$ to get 
    \begin{equation*}
         \Res\left( \sum_{i=1}^n d_i\right) =  \Res\left( \sum_{i=1}^n \pi_i^2 \right) - c(n-1)\Res \left( \sum_{i=1}^n\pi_i\right) + \sum_{i=1}^n\left(\alpha e^{x_i} + \beta e^{2x_i} \right). 
    \end{equation*}
    From the fact that $\pi_i = X_i y_i^{\rat}$ and the expression for $y_i^{\rat}$ given by~\eqref{eqn: Cherednik's Dunkls}, we trivially have 
    $\Res ( \sum_{i=1}^n\pi_i) = - \sum_{i=1}^n \partial_{x_i}$. By~\cite[Lemma A.2]{DunklGorin}, we have
    \begin{equation*}
         \Res\left( \sum_{i=1}^n \pi_i^2 \right) = \Delta - \sum_{i<j}^n c \coth \left( \frac{x_i-x_j}{2}\right) (\partial_{x_i} - \partial_{x_j}), 
    \end{equation*}
    as required. Note that the term $c(n-1)\sum_{i=1}^n \partial_{x_i}$ can be removed from the operator $\Res( \sum_{i=1}^n d_i)$, up to an additive constant, by conjugation with $\exp(\frac12c(n-1)\sum_{i=1}^n x_i)$.
\end{proof}

\addtocontents{toc}{\protect\setcounter{tocdepth}{-1}}
\subsection*{Acknowledgements}
The author would like to express gratitude to L.\ Rybnikov for his insightful and invaluable advising and mentorship, and in particular, for pointing out the centraliser result presented in Appendix~\ref{app: centraliser}, and likewise to M.\ Feigin for his help with the development of this paper, especially for the discussions during the initial stages of the work on Section~\ref{sec: differential case}.
The author is also very grateful to A.\ Kalmykov for many useful discussions 
and to I.\ Cherednik, M.\ Halln\"as, and J.\ Lamers for helpful comments and suggestions. 

This work was funded by a CRM-ISM postdoctoral fellowship held at Universit\'e de Montr\'eal, where the majority of this work took place, and by the Max Planck Institute for Mathematics in Bonn. The author would like to thank CRM and the Max Planck Institute for this financial support and for their hospitality. 
The author was also partially supported by the Fondation Courtois during his stay at Universit\'e de Montr\'eal.

\subsection*{Use of AI} ChatGPT (OpenAI) was used by L.\ Rybnikov to assist in developing and writing up the proof of Theorem~\ref{morse:theorem} in Appendix~\ref{app: centraliser}. It was also used to help check the mathematical arguments and proofread the manuscript.

\addtocontents{toc}{\protect\setcounter{tocdepth}{1}}
\appendix

\section{Proof of formula~\eqref{eqn: higher powers}} \label{app: higher powers}

We indicate here how to show that for the elements $D_i$ given by~\eqref{eqn: D for higher powers}, the operator~\eqref{eqn: higher powers} equals $\Res(\sum_{i=1}^n D_i)$. Unpacking the definition, we have 
$D_i = T^+_{i,n-1} D_n T^-_{n-1,i}$ with 

\begin{align}
    D_n &= b^3 X_n^{-2}Y_n X_n^{-1} Y_n  + a^3 X_n^{-1} Y_n^{-1} X_n^{-2} \label{line 1} 
    \\
    & \qquad + ab^2 \left(X_n^{-3}Y_n + X_n^{-2}Y_n X_n^{-1} + q X_n^{-1}\cT X_n^{-2} Y_n \right) \label{line 2} \\
    &\qquad + a^2 b \left( X_n^{-3} + q X_n^{-1} \cT X_n^{-2} + q^2 (X_n^{-1}\cT)^2 X_n^{-1} \right), \label{zero shift} \\ \nonumber
\end{align}
where we used a number of times that $Y_n^{-1}X_n^{-1} = q \cT X_n^{-1}Y_n^{-1}$.

Let us first calculate the contribution corresponding to the expression on line~\eqref{zero shift}.
Using relations~\eqref{eqn: T_k and X_i} and identity~\eqref{eqn: Ts past X_n} (used twice), we have

\begin{equation}\label{zero shift I}
    \Res\left( \sum_{i=1}^n T^+_{i,n-1} X_n^{-3} T^-_{n-1,i} \right) = \sum_{i=1}^n X_i^{-3} +   \sum_{\substack{i,j=1 \\ i \neq j}}^n \frac{(1-\tau^2)}{X_i^2 X_j} + 
     \sum_{i < j < k}^n \frac{(1-\tau^2)^2}{X_i X_j X_k}.
\end{equation}
Similarly, using relations~\eqref{eqn: T_k and X_i} and identity~\eqref{eqn: Ts past X_1} (used twice), we get

\begin{equation}\label{zero shift II}
    \Res\left( \sum_{i=1}^n T^+_{i,n-1} (X_n^{-1}\cT)^2 X_n^{-1} T^-_{n-1,i} \right) = \sum_{i=1}^n X_i^{-3} +   \sum_{\substack{i,j=1 \\ i \neq j}}^n \frac{(1-\tau^{-2})}{X_i^2 X_j} + 
     \sum_{i < j < k}^n \frac{(1-\tau^{-2})^2}{X_i X_j X_k}.
\end{equation}
By a similar (but slightly more involved) calculation, using relations~\eqref{eqn: T_k and X_i}, identity~\eqref{eqn: Ts past X_n}, as well as a more general version of identity~\eqref{eqn: Ts past X_1}, namely that for $i > j$,
\begin{equation*}
        T^-_{i-1, j}X_j^{-1} = X_i^{-1}T^-_{i-1, j} + (\tau - \tau^{-1}) \sum_{k=j}^{i-1} X_k^{-1} T^-_{i-1, k+1} T^-_{k-1,j}, 
\end{equation*}
we get that $\Res\left( T^+_{i,n-1} X_n^{-1}\cT X_n^{-2} T^-_{n-1,i} \right)$ equals 

\begin{align*}
    X_i^{-3} +   \sum_{j=i+1}^n \frac{(1-\tau^2)}{X_i^2 X_j} + \sum_{j=1}^{i-1} \frac{(1-\tau^{-2})}{X_i X_j^2} 
     -  \sum_{j=1}^{i-1} \frac{(\tau - \tau^{-1})^2}{X_i^2 X_j} -  \sum_{j = 1}^{i-1} \sum_{k = j+1, \, k \neq i}^n \frac{(\tau - \tau^{-1})^2}{X_i X_j X_k}.
\end{align*}
Summing the preceding expression over $i$ from $1$ to $n$, and combining the result with~\eqref{zero shift I} and \eqref{zero shift II} gives the coefficient of the trivial shift in the operator~\eqref{eqn: higher powers} (the last line of formula \eqref{eqn: higher powers}). 

Now we compute the contributions corresponding to each of the three terms on line~\eqref{line 2} in turn, using similar tools as in the proof of Theorem~\ref{thm: VD-E op with more params}.
Firstly, it is easy to calculate the coefficient at $t_1$ in the operator $\Res \left( \sum_i T^+_{i,n-1} X_n^{-3}Y_n T^-_{n-1,i} \right)$.
Secondly, using identity~\eqref{eqn: Ts past X_n}, we get 
\begin{equation*}
    \Res \left( \sum_{i=1}^n T^+_{i,n-1} X_n^{-2}Y_n X_n^{-1} T^-_{n-1,i} \right) = 
    \Res \left( \sum_{i=1}^n \tau^{1-i}  T^+_{i,n-1}  \left(q^{-1} X_n^{-3} + (1-\tau^2)\sum_{j=1}^{n-1} X_n^{-2}X_j^{-1}\right) t_n \right),
\end{equation*}
wherein the coefficient at $t_1$ is easily seen to be
    \begin{equation*}
        \tau^{1-n} 
        \left(\prod_{j = 2}^n \frac{\tau^2 X_1 - X_j}{X_1 - X_j} \right) \left( q^{-1}X_1^{-3} + (1-\tau^2)\sum_{j=2}^{n} X_1^{-2}X_j^{-1} \right).
    \end{equation*}
Thirdly, we combine these with the result of
Lemma~\ref{lem: a Res} below 
to get the total coefficient at $t_1$ in~\eqref{eqn: higher powers}. Coefficients at other $t_i$ are obtained by $\fS_n$-invariance
of the operator~\eqref{eqn: higher powers}.

Finally, we compute the contribution corresponding to the last two terms from line~\eqref{line 1}.
It is easy to compute the coefficient of $t_n^{-1}$ in 
\begin{equation*}
    \Res \left( \sum_{i=1}^n T^+_{i,n-1} X_n^{-1} Y_n^{-1} X_n^{-2} T^-_{n-1,i} \right) = 
    \Res \left( q^2 \sum_{i=1}^n \tau^{n-i} (T^{-1})^-_{i-1,1} X_1^{-3} t_1^{-1} \right),
\end{equation*}
and coefficients at other $t_i^{-1}$ are obtained by $\fS_n$-invariance.
Similarly, it is easy to compute the coefficient of $t_1^2$ in 
\begin{align}\label{eqn: for t1t2}
    \Res &\left(\sum_{i=1}^n T^+_{i,n-1} X_n^{-2}Y_n X_n^{-1} Y_n T^-_{n-1,i}\right) \nonumber \\
    &= 
    \Res \left( \sum_{i=1}^n \tau^{1-i} T^+_{i,n-1} X_n^{-2} t_n (s_{n-1} \cdots s_1) (T^{-1})^+_{1,n-1} X_n^{-1} t_n  \right).
\end{align}
Note that the coefficient of $t_1 t_2$ in~\eqref{eqn: for t1t2} can only come from the terms in the sum in~\eqref{eqn: for t1t2} with $i=1, 2$; from $i=2$ term, we get
    \begin{equation}\label{eqn: i=2}
        \frac{q\tau^{2(1-n)}(1-\tau^2)}{X_1X_2(qX_2-X_1)}\left(\prod_{l \neq 1,2}^n \frac{(\tau^2 X_1 - X_l)(\tau^2 X_2 - X_l)}{(X_1- X_l)(X_2 - X_l)} \right);
    \end{equation}
    and from $i=1$ term, we get
    \begin{equation}\label{eqn: i=1}
        \frac{q\tau^{2(1-n)}(1-\tau^2)\left( (1+q-\tau^2)X_2 - \tau^2 X_1\right)}{X_1X_2(qX_1 - X_2)(qX_2-X_1)}\left(\prod_{l \neq 1,2}^n \frac{(\tau^2 X_1 - X_l)(\tau^2 X_2 - X_l)}{(X_1- X_l)(X_2 - X_l)} \right).
    \end{equation}
    The sum of~\eqref{eqn: i=2} and~\eqref{eqn: i=1} gives the total coefficient at $t_1 t_2$.
Coefficients at other $t_i^2$ and $t_i t_j$ are obtained by $\fS_n$-invariance. This completes the proof of formula~\eqref{eqn: higher powers}.

\begin{lemma}\label{lem: a Res} 
For $i=1, \dots, n$, let 
\begin{equation*}
    E_i = T^+_{i,n-1}X_n^{-1}\cT X_n^{-2} Y_n T^-_{n-1,i}.
\end{equation*}
Then the coefficient at $t_1$ in the operator $\Res \left( \sum_{i=1}^n E_i \right)$
equals
\begin{align*}
        \tau^{1-n} 
        \left(\prod_{j = 2}^n \frac{\tau^2 X_1 - X_j}{X_1 - X_j} \right) \left( X_1^{-3} + (1-\tau^{-2})\sum_{i=2}^{n} X_1^{-2}X_i^{-1} \right). \\
\end{align*}
\end{lemma}

\begin{proof}
    Firstly, using relations~\eqref{eqn: T_k and X_i}, \eqref{eqn: Y_i in terms of pi}, and \eqref{eqn: action of pi}, we get
    \begin{equation*}
        \Res(E_1) = \Res \left( X_1^{-1} T^+_{1,n-1} X_n^{-2} t_n \right).
    \end{equation*}
    Hence, due to~\eqref{eqn: action of T_k}, the coefficient at $t_1$ in $\Res(E_1)$ is
    \begin{equation*}
        \tau^{1-n} 
        \left(\prod_{j = 2}^n \frac{\tau^2 X_1 - X_j}{X_1 - X_j} \right) X_1^{-3}.
    \end{equation*}
    Similarly, for any $i \in \{2, \dots, n\}$,
    \begin{align}
        \Res(E_i) &=  \tau^{1-i} \Res \left( X_i^{-1}T^-_{i-1,1} T^+_{1,n-1} X_n^{-2} t_n \right) \nonumber \\
                  &= \tau^{1-i} \Res \left( X_i^{-1}T^-_{i-1,2} T^+_{2,n-1} X_n^{-2} t_n \right) \label{first term}\\
                  &\qquad + \tau^{1-i} (\tau - \tau^{-1})\Res \left( X_i^{-1}T^-_{i-1,2} T^+_{1,n-1} X_n^{-2} t_n \right),  \label{second term}
    \end{align}
    where we used that $T_1^2 = 1 + (\tau - \tau^{-1})T_1$ by relation~\eqref{eqn: Hecke relations}. The expression on line~\eqref{first term} gives no terms containing $t_1$. 
    Using braid relations, we get (see, e.g., \cite[Lemma 4.3]{Feigin_2023}) that
   \begin{equation*}
       T^-_{i-1,2} T^+_{1,n-1} = T^+_{1,n-1}T^-_{i-2,1},
   \end{equation*}
   and since $X_n^{-2} t_n$ commutes with $T_k$ for $k \leq n-2$, it follows that the expression~\eqref{second term} equals
   \begin{equation*}
        (1 - \tau^{-2})\Res \left( X_i^{-1}T^+_{1,n-1} X_n^{-2} t_n  \right).
   \end{equation*}
   One can now see using~\eqref{eqn: action of T_k} that the coefficient at $t_1$ in the last expression is as required.
\end{proof}

\section{Explicit formula for a Hamiltonian from Example~\ref{ex: generalised VD-E}}\label{app: generalisation of VD-E}

With notation as in Example~\ref{ex: generalised VD-E}, the operator $\Res(eB_ne)$ for $n=2$ is proportional to:

\begin{align*}
    &\beta_1 \sum_{i=1}^2 \frac{1}{X_i^2} \left( \prod_{k=0}^{2}  \prod_{j \neq i}^2 \frac{q^k \tau^2 X_i - X_j}{q^k X_i - X_j} \right) t_i^3 +
     \beta_2\sum_{i=1}^2 \frac{1}{X_i^2} \left( \prod_{k=0}^{2}  \prod_{j \neq i}^2 \frac{X_i - q^k \tau^2 X_j}{ X_i - q^k X_j} \right) t_i^{-3}\\
    &\qquad + q^2 \beta_1 \sum_{i \neq j}^2 \frac{(\tau^2-1)(\tau^2-q)\left((1+q)X_i + X_j\right)(\tau^2 X_i - X_j)}{X_i(q^2X_i - X_j)(qX_j - X_i)(X_i - X_j)} 
         t_i^2 t_j\\
         &\qquad + q^{-1} \beta_2 \sum_{i \neq j}^2 \frac{(\tau^2-1)(\tau^2-q)\left((1+q)X_i + q X_j\right)( X_i - \tau^2 X_j)}{X_i(qX_i - X_j)(q^2X_j - X_i)(X_i - X_j)} 
         t_i^{-2} t_j^{-1}\\
    &\qquad + \sum_{i=1}^2 \left( \frac{\beta_3}{X_i} + \frac{\beta_4}{X_i^2}\right) \left( \prod_{k=0}^{1}  \prod_{j \neq i}^2 \frac{q^k \tau^2 X_i - X_j}{q^k X_i - X_j} \right) t_i^2 \\
        &\qquad +  \sum_{i=1}^2 \left( \frac{\beta_5}{X_i} + \frac{\beta_6}{X_i^2}\right) \left( \prod_{k=0}^{1}  \prod_{j \neq i}^2 \frac{X_i - q^k \tau^2 X_j}{X_i - q^k X_j} \right) t_i^{-2} \\
    &\qquad + q\frac{(\tau^2-1)(\tau^2-q)(X_1 + X_2)}{(qX_1 - X_2)(qX_2 - X_1)} \left( \beta_3 + q(1+q)^{-1} \beta_4 \left(\frac{1}{X_1} + \frac{1}{X_2}\right) \right) t_1t_2 \\
    &\qquad +  \frac{(\tau^2-1)(\tau^2-q)(X_1 + X_2)}{(qX_1 - X_2)(qX_2 - X_1)} \left( \beta_5 + (1+q)^{-1} \beta_6 \left(\frac{1}{X_1} + \frac{1}{X_2}\right) \right) t_1^{-1}t_2^{-1} \\
    &\qquad + \gamma_1 \sum_{i \neq j}^2 \frac{(\tau-\tau^{-1})(q-\tau^2)}{X_iX_j} 
         \left( \prod_{k=0}^{1} \frac{q^k \tau^2 X_i - X_j}{q^k X_i - X_j} \right) t_i t_j^{-1}\\
    &\qquad +  \sum_{i=1}^2\left( \beta_7  + \frac{\gamma_2}{X_i^2} + \frac{\gamma_3}{X_i} +\sum_{j \neq i}^2 \frac{\gamma_4}{X_iX_j}\right) \left( \prod_{j \neq i}^2 \frac{\tau^2 X_i - X_j}{X_i - X_j} \right) t_i \\
    &\qquad + \sum_{i=1}^2\left( \beta_8  + \frac{\gamma_5}{X_i^2} + \frac{\gamma_6}{X_i} +\sum_{j \neq i}^2 \frac{\gamma_7}{X_iX_j}\right) \left( \prod_{j \neq i}^2 \frac{X_i - \tau^2 X_j}{X_i - X_j} \right) t_i^{-1} \\
    &\qquad + \sum_{i=1}^2 \left( \frac{\gamma_8}{X_i^2} + \frac{\gamma_9}{X_i} \right) + \frac{\gamma_{10}}{X_1X_2} + \frac{\gamma_{11}}{(qX_1-X_2)(qX_2-X_1)}, 
\end{align*}
where
\begin{align*}
    &\beta_1 = q^{-1}  a_{10}^2c_2, \quad \beta_2 = q^2  a_{9}^2c_2, \quad \beta_3 = \tau a_{10} c_1, \quad \beta_4 = \tau (q^{-1} +1) a_7a_{10}c_2, \quad \beta_5 = \tau a_9 c_3, \\
    &\beta_6 = \tau q(1+q)a_8a_{9}c_2, \quad \beta_7 = \tau^2 b_1, \quad \beta_8 = \tau^2 b_4
\end{align*}
are independent parameters, and the other constants (which are not independent of $\beta_i$) are 
\begin{align*}
    &\gamma_1 = a_9a_{10}c_2, \quad  \gamma_2 = \tau^2\left( a_7^2 + (q+q^{-1})a_8a_{10} \right)c_2, \quad \gamma_3 = \tau^2(a_7c_1+a_{10}c_3),\\
    & \gamma_4 = (\tau^2-1)(q-\tau^2)a_8a_{10}c_2, \quad \gamma_5 = \tau^2\left( q a_8^2 + (1+q^2)a_7a_{9} \right)c_2, \quad \gamma_6 = \tau^2(a_9c_1+a_{8}c_3), \\
    & \gamma_7 =  (\tau^2-1)(q-\tau^2)a_7a_{9}c_2, \quad \gamma_8 = \tau ^3(1+q)  \left(a_7 a_8+ \left(q-1+q^{-1}\right)a_9 a_{10}\right)c_2, \\
    & \gamma_9 =  \tau^3 (a_8 c_1 + a_7c_3), \quad \gamma_{10} = \tau(q-\tau^2)(\tau^2-1)\left(a_7a_8 + (q+1+q^{-1})a_9 a_{10}\right)c_2, \\ 
    &\gamma_{11} = - \tau^{-1}(1+q)(\tau^2-q)^2(\tau^2-1)^2 a_9 a_{10}c_2,
\end{align*}
and recall that $b_1 = a_1a_5$, $c_1 = a_1a_6 + a_2a_3a_5$, $c_2 = a_2a_3a_6$, and $c_3 = a_2a_4$.

\section{Centraliser of Van Diejen's operator (by Leonid Rybnikov)}\label{app: centraliser}

We show that the higher integrals for the Hamiltonian~\eqref{eqn: VD-E op} obtained from the DAHA and those of
Van Diejen generate the same algebra. In fact, the Hamiltonian
determines this algebra uniquely as its centraliser in the algebra of
$\fS_n$-invariant rational $q$-difference operators.

Assume that $q,\tau,\tau_0,\ldots,\tau_3 \in \C^\times$, that $q$ is not a root of unity, and that the Hecke symmetriser
$e$ is defined. Thus, with $t=\tau^2$ and $[r]_t=1+t+\cdots+t^{r-1}$,
we have $[r]_t\ne0$ for $1\le r\le n$. Put
\[
 d^2=\frac{q\tau_0\tau_3}{\tau_1\tau_2},\qquad
 \eta=d\tau^{1-n},\qquad \kappa=\eta^2=b_4,\qquad
 W_i(a)=\prod_{j\ne i}^n\frac{aX_i-X_j}{X_i-X_j}.
\]
The Hamiltonian $H$~\eqref{eqn: VD-E op} can be rewritten in the following form 
\begin{equation}\label{morse:H}
\begin{split}
 H={}& C_0+\sum_{i=1}^n\bigl(A_i(t_i-1)+B_i(t_i^{-1}-1)\bigr),\\
 C_0={}&[n]_t+d^2[n]_{t^{-1}},\\
 A_i={}&(1-\tau_0 X_i^{-1})(1-\tau_3 X_i^{-1})W_i(t),\\
 B_i={}&d^2(1-\tau_1 X_i^{-1})(1-\tau_2 X_i^{-1})W_i(t^{-1}).
\end{split}
\end{equation}

From Section~\ref{sec: gen vD}, we have the integrals $L_m \coloneqq \Res(e\widetilde D_n^{\,m}e)$ for $m\ge1$, where we assume the specialisation~\eqref{eqn: b_i for VD-E}. We can rewrite \eqref{eqn: almost VD-E}--\eqref{eqn: D tilde} as
\begin{equation}\label{eqn: D tilde rewritten}
 \widetilde D_n=(1-\tau_0 \mathcal{X})(1-\tau_3 \mathcal{X})Y_n+
       \kappa\cT^{-1}Y_n^{-1}+\tau^{1-n}d^2(\tau_1+\tau_2)\mathcal{X},
 \qquad \mathcal{X}=X_n^{-1}(1-\tau^{1-n}Y_n^{-1}),
\end{equation}
using that $Y_n^{-1}X_n^{-1}=q\cT X_n^{-1}Y_n^{-1}$. 

Denote by $H_r^{\mvd}$ the
integrals of \cite{vD} in the normalisation of \cite[(6.1)]{vDE}.
In the latter formula use
\begin{equation}\label{eqn: substitution}
 \mathbf t=t,\qquad \mathbf t_a=\tau_a/\tau_3 \ \ (a=0,1,2),\qquad
 q^{x_j^{\rm lat}}=t^{n-j}q^{\lambda_j}=\tau_3/X_j,\qquad
 \mathbf T_j=t_j^{-1}.
\end{equation}
Choose the square root $\sqrt{q\mathbf t_0/(\mathbf t_1\mathbf t_2)}=d$
and put $J_r=\eta^r H_r^{\mvd}$. Comparing the coefficient of $t_1$ in
the proof of Theorem~\ref{thm: VD-E op with more params} and using \eqref{morse:H} gives
\begin{equation}\label{morse:first}
 H=\tau^{n-1}[n]_t L_1=\tau^{n-1}J_1+C_0.
\end{equation}

\begin{theorem}\label{morse:theorem}
Let $\bD=\C(X_1,\ldots,X_n)\rtimes\mathbb Z^n$, where $\mathbb Z^n$
acts by the $q$-shifts $t_i$. Then
\[
 \C[L_1,\ldots,L_n]
 =\C[J_1,\ldots,J_n]=\operatorname{Cent}_{\bD^{\fS_n}}(H),
\]
where $\operatorname{Cent}$ denotes the centraliser.
More precisely,
\begin{equation}\label{morse:tri}
 L_m=(-1)^{m-1}\frac{[m]_t}{[n]_t}\,J_m+
 P_m(J_1,\ldots,J_{m-1}),\qquad 1\le m\le n,
\end{equation}
where $P_m$ has weighted degree at most $m$ for $\deg J_r=r$.
\end{theorem}

\begin{proof}
Write $\mZ=\operatorname{Cent}_{\bD^{\fS_n}}(H)$. Both families of integrals lie in $\mZ$
by \eqref{morse:first}, Corollary~\ref{cor: invariance} above, and \cite[Theorem~4]{vDE}.
Indeed, the coefficients in \cite[(6.1)]{vDE} with the substitution~\eqref{eqn: substitution} are equivariant under
permutations. For partitions with sufficiently
large gaps and last part, the lattice commutators agree coefficient by
coefficient with the unrestricted ones. These points are Zariski dense
since the gaps and the last part vary independently. The resulting rational
identities extend in the parameters after clearing denominators.

Following the method of Letzter and Stokman \cite{LS}, put
\[
 u_i=X_{i+1}/X_i\ (i<n),\quad u_n=X_n^{-1},\qquad
 y_i=\tau^{n+1-2i}t_i,\qquad v_i=y_i+\kappa y_i^{-1}.
\]
The coefficients of $H$ are regular at $u=0$, with constant term
$h(t_1,\ldots,t_n)=\tau^{n-1}\sum_i v_i$. We claim that every
$Q\in\mZ$ is regular there and that evaluation of its coefficients at $u=0$
defines an injective homomorphism $\gamma$ on $\mZ$.

Indeed, expand $Q=\sum_\alpha u^\alpha Q_\alpha(t_1,\ldots,t_n)$ in
the iterated Laurent series field $\C((u_n))\cdots((u_1))$. Its support
is well-ordered lexicographically, with $u_1$ first. If there is an exponent
outside $\mathbb Z_{\ge0}^n$, take the least such $\alpha$.
Every $\alpha-\beta$ with $0\ne\beta\in\mathbb Z_{\ge0}^n$ is
smaller and still outside $\mathbb Z_{\ge0}^n$. Hence the coefficient of $u^\alpha$
in $[H,Q]$ gives
\begin{equation}\label{morse:unique}
 \bigl(h(q^{\lambda_1}t_1,\ldots,q^{\lambda_n}t_n)-h(t_1,\ldots,t_n)\bigr)
 Q_\alpha=0,\qquad \lambda_i=\alpha_{i-1}-\alpha_i,\quad \alpha_0=0.
\end{equation}
For $\alpha\ne0$, some $\lambda_i\ne0$, so the coefficient of $t_i$ in the
first factor is nonzero. This contradiction proves regularity. Indeed, if
$f/g\in\C[[u]]$ for polynomials $f,g$, then
$f\in g\C[[u]]\cap\C[u]_{(u)}=g\C[u]_{(u)}$ by faithful flatness
of completion. Applying \eqref{morse:unique} to the least exponent of any
nonzero $Q$ now gives $Q_0\ne0$. The map $\gamma(Q)=Q_0$ is multiplicative
since all shifts rescale the $u_i$.

\smallskip\noindent
\textbf{The two types of walls.}
Set all $u_j$ except $z=u_i$ equal to zero. This preserves products.
Let $K$ be the fraction field of the group algebra of shifts fixing $z$.
With $T=t_i$ and $s=q^{-1}$ we have $Tz=szT$. Up to addition of an
element of $K$ and multiplication by a nonzero element of $K$, the
restriction of $H$ is

\begin{equation}\label{morse:walls}
 L=\begin{cases}
 \displaystyle\frac{t-z}{1-z}\,T+\frac{1-tz}{1-z}\,VT^{-1},
      &i<n,\quad V=t_it_{i+1},\\[6pt]
 (1-\tau_0z)(1-\tau_3z)(T-1)
 +d^2(1-\tau_1z)(1-\tau_2z)(T^{-1}-1),&i=n .
 \end{cases}
\end{equation}
In the first line the common multiplier is
$t^{n-i-1}+\kappa t^{i-1}/V$.

Write $L=A(z)T+B(z)T^{-1}+C(z)$ and let
$R=\sum_{j=l}^m g_j(z)T^j$ be the restriction of $Q$. We want to show $R\in K[L]$. If $m\ge0$,
comparison of the coefficients of $T^{m+1}$ in $LR=RL$ gives
\[
 A(z)g_m(sz)=g_m(z)A(s^mz),\qquad
 g_m(z)=c\prod_{j=0}^{m-1}A(s^jz),\quad c\in K.
\]
Indeed, the quotient of $g_m$ by the product is a rational function
invariant under $z\mapsto sz$, hence constant in $z$. Subtracting $cL^m$
lowers $m$ and preserves commutation with $L$. It remains to exclude a
nonzero remainder supported on strictly negative powers of $T$.

For $i<n$, the transposition $(i,i+1)$ sends $(z,T)$ to $(z^{-1},V/T)$
and preserves the wall, since it only rescales the neighbouring coordinates
by $z$. It fixes $K$ pointwise and preserves both $R$ and $L$. The
remainder therefore has symmetric support in the powers of $T$.

For $i=n$, let $z^2a(T)$ and $z^b p(T)$ be respectively the leading terms of $L$ and
of the remainder at $z=\infty$. Comparing the terms of degree $b+2$ gives
\[
 a(s^bT)p(T)=p(s^2T)a(T),\qquad
 a(T)=\tau_0\tau_3\bigl(T+qT^{-1}-1-q\bigr).
\]
Comparing the highest and lowest powers of $T$ forces the extreme exponents
in $p$ to be $b/2$ and $-b/2$. They cannot both be negative. Thus in
either case $R\in K[L]$.

At $z=0$ the first line of \eqref{morse:walls} becomes $tT+V/T$, fixed by
$T\mapsto V/(tT)$, which interchanges $y_i$ and $y_{i+1}$. The second line of \eqref{morse:walls}
becomes $T+d^2/T-1-d^2$, fixed by $T\mapsto d^2/T$, which sends $y_n$
to $\kappa/y_n$. Thus $\gamma(Q)=R|_{z=0}$ is invariant under all
permutations and, by conjugation, all the transformations $y_i \mapsto \kappa/y_i$. Consequently
\begin{equation}\label{morse:bound}
 \gamma(\mZ)\subseteq\C[v_1,\ldots,v_n]^{\fS_n}
 =\C[e_1(v),\ldots,e_n(v)],
\end{equation}
where $e_r(v) = e_r(v_1, \dots, v_n)$ denotes the $r$-th elementary symmetric polynomial. Indeed, the
invariants of $y\mapsto\kappa/y$ in $\C[y^{\pm1}]$ are $\C[y+\kappa/y]$.

\smallskip
\noindent\textbf{The Van Diejen generators.}
The highest total Laurent degree of a polynomial in $v$ is obtained by
replacing $v_i$ by $y_i$ in its top homogeneous part. The shifts of Van Diejen's integrals $J_r$
have exponents in $\{0,\pm1\}^n$ with at most $r$ nonzero entries. Thus
by \eqref{morse:bound} the degree-$r$ part of $\gamma(J_r)$ is a multiple
of $e_r(y)$. For $J_-=\{1,\ldots,r\}$ and $J_+=\varnothing$,
\cite[(6.1)]{vDE} gives the coefficient of $t_1\cdots t_r$ in $\gamma(J_r)$ as
\[
 \eta^r d^{-r}t^{\binom r2+r(n-r)}
 =\tau^{r(n-r)}.
\]
This is precisely the factor in $y_1\cdots y_r$. Thus
$\gamma(J_r)=e_r(v)+\text{terms of degree less than }r$. This proves equality in
\eqref{morse:bound} and, by injectivity of $\gamma$, that $\mZ=\C[J_1,\ldots,J_n]$.

\smallskip\noindent
\textbf{The integrals from DAHA.}
Terms containing $\mathcal{X}$ in~\eqref{eqn: D tilde rewritten} vanish at $u_n=0$ by simultaneous scaling of
the $X_i$. The surviving terms $Y_n$ and $\kappa\cT^{-1}Y_n^{-1}$
have total shift degrees $1$ and $-1$. Thus $\deg\gamma(L_m)\le m$,
and its part of degree $m$ is $K_m \coloneqq \gamma(\Res(eY_n^me))$.
Here $\gamma$ extends to all regular operators. By \eqref{eqn: Y_i in terms of pi}--\eqref{eqn: action of T_k inverse}, the
coefficients of words in $T_i,Y_i^{\pm1}$ belong to the algebra generated
by the regular functions $(1-q^a X_i/X_j)^{-1}$, $a\in\mathbb Z$, $i\ne j$.

For an $r$-subset $S \subseteq \{1, \dots, n\}$, define $Y_S=\prod_{i\in S}Y_i$ and
$N(S)=\#\{(i,j)\mid i\in S,\,j\notin S,$ $i<j\}$. Replacing $i+1\in S$ by
$i\notin S$ multiplies $eY_Se$ by $t$, since $Y_i=T_iY_{i+1}T_i$ and
$eT_i=T_ie=\tau e$. Hence $eY_Se=t^{N(S)}eY_{S_*}e$ for
$S_*=\{n-r+1,\ldots,n\}$. The fraction of the total weight
$t^{N(S)}$ contributed by subsets containing $n$ is the ratio of Gaussian
binomials $\binom{n-1}{r-1}_t/\binom nr_t=[r]_t/[n]_t$. Since symmetric
polynomials in $Y$ commute with $e$, we obtain
\begin{equation}\label{morse:series}
 \prod_{i=1}^n(1-wY_i)\sum_{m\ge1}eY_n^m e\,w^m
 =e\,wY_n\prod_{i<n}(1-wY_i)e
 =\sum_{r=1}^n(-1)^{r-1}\frac{[r]_t}{[n]_t} e_r(Y)e\,w^r .
\end{equation}

Let $M_r:=\gamma(\Res(e_r(Y)e))$.
We now verify that $M_r = e_r(y)$.
Applying $\gamma\circ\Res$ to \eqref{morse:series} gives, for $m\le n$,
\begin{equation}\label{morse:rec}
 K_m+\sum_{j=1}^{m-1}(-1)^j M_j K_{m-j}
 =(-1)^{m-1}\frac{[m]_t}{[n]_t} M_m,
\end{equation}
where we used that $\Res$ is multiplicative on the spherical DAHA. 
As all $K_m$ are symmetric in $y$ by
\eqref{morse:bound}, so are the $M_r$ by induction. Moreover, $M_r$ is
supported on square-free monomials of degree $r$. Indeed, for symmetric $f$,
\[
 Y_k(t_{k+1}\cdots t_n f)=\tau^{n+1-2k}\,t_k\cdots t_n f
\]
by \eqref{eqn: Y_i in terms of pi}--\eqref{eqn: action of pi}. Thus $Y_{S_*}e=\tau^{r(r-n)}t_{n-r+1}\cdots t_n e$.
Since $e_r(Y)e=\binom nr_t\,eY_{S_*}e$ and the left symmetriser only
permutes these shifts, $M_r$ is a multiple of $e_r(y)$. Setting all $t_i=1$ gives the action on the
constant function $1$, namely $e_r(\tau^{n-1},\ldots,\tau^{1-n})
=\tau^{r(r-n)}\binom nr_t\ne0$, so the multiple is one.

By \eqref{morse:rec}, $K_m-(-1)^{m-1}([m]_t/[n]_t)e_m(y)$ is a polynomial
in $e_1(y),\ldots,e_{m-1}(y)$. Replacing these by $\gamma(J_1),\ldots,\gamma(J_{m-1})$
matches the top degree. All lower degrees already lie in the algebra of
their symbols. Injectivity of $\gamma$
gives \eqref{morse:tri}, whose diagonal is
nonzero throughout, proving the theorem.
\end{proof}

\addtocontents{toc}{\protect\setcounter{tocdepth}{-1}}
\bibliographystyle{plain}\bibliography{ref.bib}
 
 \end{document}